\documentclass[11pt,a4paper]{article}

\usepackage[T1]{fontenc}
\usepackage{amsmath,amssymb,amsthm,mathtools}
\usepackage[shortlabels]{enumitem}

\usepackage[top=2.8cm,bottom=2.8cm,left=2cm,right=2cm]{geometry}
\usepackage{lmodern,microtype}
\usepackage[numbers,sort&compress]{natbib}
\setlist{itemsep=2pt,topsep=4pt,parsep=1pt}
\usepackage{aliascnt}
\usepackage[hidelinks]{hyperref}

\usepackage[nameinlink,noabbrev]{cleveref}
\newtheorem{theorem}{Theorem}[section]

\newaliascnt{lemma}{theorem}
\newtheorem{lemma}[lemma]{Lemma}
\aliascntresetthe{lemma}
\crefname{lemma}{Lemma}{Lemmas}
\Crefname{lemma}{Lemma}{Lemmas}

\newaliascnt{proposition}{theorem}
\newtheorem{proposition}[proposition]{Proposition}
\aliascntresetthe{proposition}
\crefname{proposition}{Proposition}{Propositions}
\Crefname{proposition}{Proposition}{Propositions}

\newaliascnt{corollary}{theorem}
\newtheorem{corollary}[corollary]{Corollary}
\aliascntresetthe{corollary}
\crefname{corollary}{Corollary}{Corollaries}
\Crefname{corollary}{Corollary}{Corollaries}

\theoremstyle{plain}
\newaliascnt{definition}{theorem}
\newtheorem{definition}[definition]{Definition}
\aliascntresetthe{definition}
\crefname{definition}{Definition}{Definitions}
\Crefname{definition}{Definition}{Definitions}

\theoremstyle{plain}
\newaliascnt{example}{theorem}
\newtheorem{example}[example]{Example}
\aliascntresetthe{example}
\crefname{example}{Example}{Examples}
\Crefname{example}{Example}{Examples}

\theoremstyle{plain}
\newaliascnt{remark}{theorem}
\newtheorem{remark}[remark]{Remark}
\aliascntresetthe{remark}
\crefname{remark}{Remark}{Remarks}
\Crefname{remark}{Remark}{Remarks}

\newcommand{\G}{\mathsf G}
\newcommand{\eu}{\mathrm e}
\newcommand{\C}{\mathcal C}
\newcommand{\EC}{\mathcal E_{\C}}
\newcommand{\X}{\mathcal X}
\newcommand{\1}{\mathbb{I}}
\DeclarePairedDelimiterXPP{\E}[1]{\mathbb E}{\{}{\}}{}{#1}
\newcommand{\Pp}{\mathbb P}
\DeclarePairedDelimiterXPP{\pk}[1]{\mathbb P}{\{}{\}}{}{#1}
\DeclarePairedDelimiterXPP{\Estar}[1]{\mathbb E^{*}}{\{}{\}}{}{#1}
\newcommand{\Law}{\mathcal L}
\newcommand{\od}{\mathbin\odot}

\def\TT{\mathsf T}

\title{Stationary Multihomogeneous Particle Systems}

\author{Enkelejd Hashorva\thanks{Department of Actuarial Science,
		University of Lausanne,
		UNIL-Dorigny, 1015 Lausanne, Switzerland,
		Email: Enkelejd.Hashorva@unil.ch}}
   \date{}

\begin{document}
\maketitle

\begin{abstract}
We study particle systems with multihomogeneous trajectory intensities.
If a shift-invariant intensity admits one jointly measurable representer,
every representer is stochastically continuous. Two-time void probabilities
determine a log-Gaussian Poisson system in dimensions one and two.
In higher dimensions three times suffice and can be necessary. We show
when stationarity passes to the components of a finite mixture of mark
laws. Beyond the Poisson case we characterise stationarity for independent
positive marks normalised at the identity and give an integrability
criterion for independent cluster representations of continuous
log-Gaussian systems on the line. We express the maximal index on amenable
unimodular groups in terms of reciprocal sojourn times.
\end{abstract}
\noindent\textit{Keywords.} Poisson particle systems, stochastic continuity,
finite mixtures, multihomogeneous measures, clusters, Pickands constants.

\section{Introduction}\label{s1}


Let $\TT$ be a locally compact second-countable Hausdorff group with
identity $e$ and left Haar measure $\lambda$. We work with unit
indices and set $\G=(0,\infty)^q$, $q\in \mathbb N$,  
$\chi(r)=\prod_{i=1}^q r_i$ and
$\vartheta(dr)=\prod_{i=1}^q r_i^{-2}dr_i$.
On $\X=(\mathbb R^q)^\TT$ with its cylindrical $\sigma$-field
$\mathcal E_{\rm cyl}$ we define scaling and shifting by
\begin{equation}\label{9}
 (S_rf)(t)=r\od f(t),\qquad (B^af)(t)=f(a^{-1}t),
 \qquad r\in\G,\ a,t\in\TT ,
\end{equation}
where $\od$ denotes coordinatewise multiplication.
Let $E$ be $\X$ or a shift- and scale-invariant path space with
the trace $\sigma$-field. A nonzero measure $\nu$ on $E$ is
\emph{multihomogeneous} if for every measurable $A$ we have
\begin{equation}\label{2}
 \nu(S_rA)=\chi(r)^{-1}\nu(A),\qquad r\in\G .
\end{equation}
We denote this class by $M(E)$ and its $\sigma$-finite members by
$M_\sigma(E)$. An $E$-valued random field $Z$ is a \emph{stochastic
representer} of $\nu$, briefly a \emph{representer}, if
\begin{equation}\label{4}
 \nu(A)=\nu_Z(A):=\E*{\int_\G\1_{\{S_rZ\in A\}}\vartheta(dr)} ,
\end{equation}
where $\1_A$ denotes the indicator of $A$. We write
$\mathbf1=(1,\ldots,1)^\top$, $\Law(Z)$ for the law of $Z$ and
$x_+=\max(x,0)$.

In \cite{Hashorva2026MRV,Hashorva2026Multihomogeneous} we study
multihomogeneous measures and their stochastic representers in
connection with multiradial regular variation. Our earlier work on
a single radial scale relates stationarity to
exponential tilting and shift-invariant classes of random fields
\cite{Htilt,Hashorva2024Shift} and to cluster representations
\cite{hashorva2025cluster,Hashorva2026ShiftGenerated}.

When $q>1$ a further symmetry arises. In view of \eqref{4},
$\nu_{S_cZ}=\nu_Z$ whenever $\prod_{i=1}^q c_i=1$.
The deterministic field $Z(t)=(\eu^t,\eu^{-t})$ on
$\mathbb R$ satisfies $B^aZ=S_{(\eu^{-a},\eu^a)}Z$.
Thus every shift of $Z$ represents the same measure.

Let $R_j$, $j\in I$, be the points of a point process on $\G$ with
intensity $\vartheta$ and attach independent copies $Z^{(j)}$ of
$Z$ as marks, independently of the points.
Write $\Pi_\nu$ for a Poisson random measure with $\sigma$-finite
intensity $\nu$ on $E$. In the light of \eqref{4} the particle
trajectories $F_j$ and their counting measure $\mathcal N$ satisfy
\begin{equation}\label{1}
 F_j=S_{R_j}Z^{(j)},\qquad
 \mathcal N=\sum_{j\in I}\delta_{F_j},\qquad
 \E*{\mathcal N(A)}=\nu_Z(A).
\end{equation}
We use the $\sigma$-field generated by counts, retaining multiplicities
and allowing infinite counts. Stationarity means invariance in law
of $\mathcal N$ under common shifts of the trajectories.
\Cref{finitecyl} relates this definition to observations of the same
particles at finitely many times.

If the initial point process is Poisson, as in Section~\ref{s4},
and $\nu_Z$ is $\sigma$-finite, then
$\mathcal N\stackrel d=\Pi_{\nu_Z}$ by marking and mapping
\cite{LastPenrose2018}. For every $a\in\TT$ we have
\begin{equation}\label{5}
 (B^a)_\#\Pi_\nu\stackrel d=\Pi_\nu
 \quad\Longleftrightarrow\quad (B^a)_\#\nu=\nu ,
\end{equation}
where $\varphi_\#\nu$ denotes the image of $\nu$ under $\varphi$
and $\stackrel d=$ equality in distribution.
 
Different choices of $Z$ in \eqref{1} may yield the same intensity.

\medskip
\noindent\textbf{Q1.} \emph{What regularity of $Z$ follows from shift
invariance of $\nu_Z$?}\par\nopagebreak\smallskip

If a shift-invariant $\nu_Z$ admits one jointly measurable representer,
every representer is stochastically continuous.

\medskip
Taking logarithms of positive marks and scales yields an additive
particle system \cite{K2010,K2011,MolchanovSPA,MSCorr}. The variogram
determines the scalar Brown--Resnick system \cite{KSD2009}.
In dimensions $q\ge3$, a stationary and a nonstationary Poisson
system with log-Gaussian marks can have the same two-time laws,
even when the positions of each particle are recorded together.

A second identification problem arises when we mix the laws of the
marks and keep $\vartheta$ fixed. By linearity of the intensity,
stationarity passes from the components to the Poisson system with
the mixed mark law.

\medskip
\noindent\textbf{Q2.} \emph{Which observations determine a Poisson particle
system with log-Gaussian marks, and for a finite mixture of mark
laws, when does stationarity of the system imply stationarity of
each component?}\par

\medskip
When $q=1$, a cluster representation uses shifted and rescaled copies
of a random field $Q$, as in the scalar mixed moving maxima construction
\cite{KSD2009}. See also \cite{KulikSoulier2020,Last2023,hashorva2025cluster}
for representations of tail measures. In higher dimensions the coordinates
may attain their maxima at different times, yet we have to choose one
origin for all $q$ coordinates.

With general initial configurations we must also account for the
effect of independent displacements \cite{Liggett1978}. The two
non-Poisson systems in \Cref{lines} have the same mark law and the
same shift-invariant intensity, yet only one is stationary.

\medskip
\noindent\textbf{Q3.} \emph{When does a particle system with independent marks
remain stationary beyond the Poisson setting, and when does it admit
a representation by independent copies of a cluster field $Q$?}\par

\medskip
Our last question concerns joint extremes and is motivated by our
work on Pickands's constant
\cite{Htilt,DombryHashorvaSoulier2018,DH17,DHW20,DHR26}.
Write $H^\nu(K)$ for
the expected number of distinct particles exceeding one in all
coordinates at a common time in a compact set $K$.
The Poisson systems with marks $(\eu^t,\eu^{-t})$ and $(1,1)$
have the same law at each fixed time. Their expected numbers of
such particles over $[0,T]$ are $1+T$ and $1$, respectively. We call the limiting mean number of
such particles per unit time the \emph{maximal index}. 

\medskip
\noindent\textbf{Q4.} \emph{Can we express the maximal index for
simultaneous exceedances in terms of $Z$ or $Q$?}\par

We answer Q1 and Q2 in Sections~\ref{s3} and~\ref{s4}, respectively,
Q3 in Sections~\ref{s5} and~\ref{ind} and Q4 in Section~\ref{s6}.
The main proofs are collected in Section~\ref{s7}.

\section{Preliminaries}\label{s2}
Given $\nu\in M_\sigma(E)$, we construct a representer $Z$ using countably many evaluations. Sections~\ref{s4}, \ref{gausscl} and~\ref{s6} specify
when we require continuous or c\`adl\`ag paths.

\subsection{Path spaces and stochastic representers}
On $E$ as in the Introduction, evaluation at fixed times shows that
$(r,f)\mapsto S_rf$ is jointly measurable and each $B^a$ is bimeasurable. Consequently, 
  \eqref{4} requires no joint measurability of $(t,\omega)\mapsto
Z(t,\omega)$. Since $\vartheta(\G)=\infty$, every measurable
scale-invariant set $A$ satisfies
\begin{equation}\label{11}
 \nu_Z(A)=
 \begin{cases}
  0,&\pk*{Z\in A}=0,\\
  \infty,&\pk*{Z\in A}>0 .
 \end{cases}
\end{equation}
Given a countable set $D\subset\TT$, let $V_D$ consist of the paths whose coordinates are
each nonzero somewhere on $D$, possibly at different times.

\begin{lemma}\label{t21}
For every $\nu\in M_\sigma(E)$ there is a countable $D\subset\TT$
such that $\nu(E\setminus V_D)=0$. Moreover, $\nu$ admits an
$E$-valued representer and every such representer $Z$ satisfies
$\pk*{Z\in V_D}=1$. If $F:E\to[0,\infty]$ is measurable and
$F(S_rf)=\chi(r)F(f)$ for all $r\in\G$ and $f\in E$, then
$\E*{F(Z)}$ is the same for all representers of $\nu$.
\end{lemma}

See \cite[Theorem~2.2]{Hashorva2026Multihomogeneous} for the general
construction using coordinate gauges. Here the countable family
$f\mapsto |f_i(h)|$, $h\in D$, suffices.

\begin{definition}\label{t22}
A \emph{regular path space} $\C$ is a subset of $\X$ stable under
\eqref{9}, equipped with the trace $\sigma$-field $\EC$, on which
$(t,f)\mapsto f(t)$ is jointly measurable. We also require that for
each nonempty compact $K$ there is a countable dense $D_K\subset K$ such that
\[
 \rho_{K,i}(f):=\sup_{t\in K}|f_i(t)|
 =\sup_{t\in D_K}|f_i(t)|<\infty,\qquad f\in\C,\quad 1\le i\le q .
\]
\end{definition}  
Thus every $\C$-valued representer is jointly measurable as a field,
and $(a,f)\mapsto B^af$ is jointly measurable on $\TT\times\C$.
Choose nonempty compact sets $C_n$ increasing
to $\TT$ such that every compact set lies in some $C_n$. The set
$D_0=\bigcup_{n\ge1} D_{C_n}$ is countable and dense in $\TT$, and
$f_i|_{D_0}=0$ implies $f_i\equiv0$.

On the space of continuous paths the trace $\sigma$-field is the
compact-open Borel $\sigma$-field and any countable dense subset of
$K$ suffices. In the c\`adl\`ag case on $\mathbb R$ we adjoin the
right-isolated points of $K$,
which are countable since the gaps to their right are disjoint.
Joint evaluation follows by approximating $t$ measurably from a
countable dense set, from the right in the c\`adl\`ag case.

\subsection{Finite-dimensional particle systems}\label{cylinders}
Given $\boldsymbol u=(u_1,\ldots,u_n)\in\TT^n$, $n\ge1$, write
$a\boldsymbol u=(au_1,\ldots,au_n)$ and
$\pi_{\boldsymbol u}f=(f(u_1),\ldots,f(u_n))$. The cylinders
$\pi_{\boldsymbol u}^{-1}A$ with $A$ Borel in $(\mathbb R^q)^n$
form an algebra generating the $\sigma$-field on $E$.
If $\mathcal N$ is a random counting measure on $E$, write
$\mathcal N_{\boldsymbol u}=(\pi_{\boldsymbol u})_\#\mathcal N$.
Each point of $\mathcal N_{\boldsymbol u}$ records the positions of
one particle at the $n$ observation times.

\begin{lemma}\label{finitecyl}
Suppose there are cylinders $C_j$, $j\ge1$, such that almost surely
$\mathcal N(C_j)<\infty$ for all $j$ and
$\mathcal N(E\setminus\bigcup_{j\ge1}C_j)=0$.
Then {\rm(i)} and {\rm(ii)} below are equivalent and imply {\rm(iii)}.
All three are equivalent if $\mathcal N$ is Poisson or if
$\mathcal N_{\boldsymbol v}$ is simple for some fixed tuple $\boldsymbol v$.
\begin{enumerate}[\rm(i),nosep]
\item $\mathcal N$ is stationary.
\item $\mathcal N_{a\boldsymbol u}\stackrel d=\mathcal N_{\boldsymbol u}$
for every $a\in\TT$ and $\boldsymbol u$.
\item $\pk*{\mathcal N_{a\boldsymbol u}(A)=0}
=\pk*{\mathcal N_{\boldsymbol u}(A)=0}$ for every $a\in\TT$,
$\boldsymbol u$ and Borel set $A$.
\end{enumerate}
\end{lemma}

If $\nu$ is the intensity of $\mathcal N$, it suffices that countably
many cylinders of finite $\nu$-mass cover $E$ up to a $\nu$-null set.
However, $\sigma$-finiteness of $\nu$ alone does not suffice.
Take $q=1$, $\TT=\mathbb Z$ and set
$\nu=\sum_{\substack{F\subset\mathbb Z\\0<|F|<\infty}}\nu_{\1_F}$ and
$\widetilde\nu=\nu+\nu_{\1_{\{0\}}}$.
Both measures are $\sigma$-finite on the countable union of disjoint
rays, by restricting each radius to $(1/m,\infty)$, $m\ge1$.
Every binary pattern at finitely many times occurs for infinitely
many $\1_F$. Thus both measures agree on cylinders, with masses
zero or infinity. Since $\nu$ is shift-invariant,
$\Pi_{\widetilde\nu}$ satisfies \Cref{finitecyl}(ii) and (iii).
However, $\widetilde\nu\{r\1_{\{j\}}:r>1\}$ equals two for $j=0$
and one for $j=1$.

On a regular path space $\C$ set
$U_{\boldsymbol K,\varepsilon}=
\bigcap_{i=1}^q\{f:\rho_{K_i,i}(f)>\varepsilon_i\}$
for $\boldsymbol K=(K_1,\ldots,K_q)$ with nonempty compact $K_i$
and $\varepsilon\in\G$. Given  a $\C$-valued $Z$ and $\nu\in M(\C)$
consider the conditions
\begin{align}
 &\pk*{Z_i\not\equiv0\text{ for }1\le i\le q}=1,\label{17}\\
 &\nu\{f:\min_{1\le i\le q}\rho_{K,i}(f)>1\}<\infty
 \quad\text{for every nonempty compact }K.\label{19}
\end{align}
Radial integration yields
\begin{equation}\label{20}
 \nu_Z(U_{\boldsymbol K,\varepsilon})
 =\chi(\varepsilon)^{-1}\E*{\prod_{i=1}^q\rho_{K_i,i}(Z)} 
\end{equation}
and hence for $\nu=\nu_Z$ \eqref{19} is equivalent to
\begin{equation}\label{21}
 \E*{\prod_{i=1}^q\rho_{K,i}(Z)}<\infty
 \qquad\text{for every nonempty compact }K.
\end{equation}
On $C(\TT,\mathbb R^q)$ for $\TT$ countable discrete or $\mathbb R^m$,
\eqref{11} shows that \eqref{17} and \eqref{19} for $\nu_Z$ are
equivalent to the tail measure conditions in Definition~2.1 of \cite{Hashorva2026MRV}
with unit indices. See (17)--(18) there for the moment formula, (24)
for the countable cover and Proposition~3.2 for representer existence.

By \eqref{2} and \eqref{19} with $K=\bigcup_{i=1}^q K_i$ we have
$\nu(U_{\boldsymbol K,\varepsilon})<\infty$. Thus, under \eqref{19},
$\nu_Z$ is $\sigma$-finite precisely when \eqref{17} holds.
Necessity follows from \Cref{t21}. Conversely, the finite-mass
cylinders $\bigcap_{i=1}^q\{f:|f_i(h_i)|>1/m\}$, $\boldsymbol h\in D_0^q$,
$m\ge1$, cover almost every path by \eqref{11} and hence \Cref{finitecyl}
applies.

If $\nu\in M_\sigma(\C)$ satisfies \eqref{19}, then the counts on all
$U_{\boldsymbol K,\varepsilon}$ are finite on one event of probability
one. It suffices to take $K_i=C_n$ and $\varepsilon_i=1/m$ for all $i$.
When $q\ge2$ and $Z\equiv\mathbf1$, a threshold on just one coordinate
leaves infinite mass since the other radii are unrestricted.

\subsection{Stationarity and normalisation at one time}\label{tilt}
Let $\mathfrak H(E)$ consist of the measurable $F:E\to[0,\infty]$
with $F(S_rf)=\chi(r)F(f)$. When $\nu_Z\in M_\sigma(E)$, stationarity
of $\Pi_{\nu_Z}$ is equivalent to
\begin{equation}\label{25}
 \E*{F(B^aZ)}=\E*{F(Z)},\qquad F\in\mathfrak H(E),\quad a\in\TT .
\end{equation}
Indeed, $\nu_{B^aZ}=(B^a)_\#\nu_Z$ and \Cref{t21}
shows that $\E*{F(Z)}$ depends only on $\nu_Z$. Conversely, apply
\eqref{25} to $F(f)=\int_\G\1_A(S_rf)\vartheta(dr)$ for measurable
$A$ and use \eqref{5}. This fixed-shift argument applies on $\X$
without joint measurability of the shifts. See also Proposition~2.5
and Corollary~2.6 of \cite{Hashorva2026Multihomogeneous}.

Inequalities, absolute values and division of vectors are coordinatewise.
Given $\boldsymbol t=(t_1,\ldots,t_q)\in\TT^q$, set
$U_{\boldsymbol t}=\{f:|f_i(t_i)|>1,\ 1\le i\le q\}$. By \eqref{4},
\[
 a(\boldsymbol t):=\nu_Z(U_{\boldsymbol t})
 =\E*{\prod_{i=1}^q|Z_i(t_i)|}.
\]
We write $\mathfrak W_f(t)=\prod_{i=1}^q|f_i(t)|$ for $f\in E$,
$t\in\TT$, and set
\begin{equation}\label{pZ}
 p_Z(u)=a(\bar u)=\E*{\mathfrak W_Z(u)},\qquad p=p_Z(e),
\end{equation}
where $\bar u=(u,\ldots,u)\in\TT^q$ for $u\in\TT$.

If $0<p_Z(u)<\infty$, define
$\Pp_u$ by
$d\Pp_u/d\Pp=\mathfrak W_Z(u)/p_Z(u)$ and write $\mathbb E_u$ for
expectation under $\Pp_u$. When $0<p<\infty$, set
\begin{equation}\label{28}
 \Pp^*=\Pp_e,\qquad \mathbb E^*=\mathbb E_e,\qquad \Law(\Theta)=\Law_{\Pp^*}(Z/|Z(e)|).
\end{equation}
Thus $|\Theta(e)|=\mathbf1$ almost surely. Take $R$ independent
of $\Theta$ with independent standard Pareto coordinates of index one.
See (16), (19)--(23) of \cite{Hashorva2026MRV} for one observation
time per coordinate. We use the following identities at $e$.

\begin{lemma}\label{norm}
If $0<p<\infty$, then
\begin{equation}\label{pareto}
 \nu_Z(\cdot\cap\{f:\mathfrak W_f(e)>0\})=p\nu_\Theta, \quad
 \nu_Z(\cdot\cap U_{\bar e})=p\Law(S_R\Theta).
\end{equation}
In particular, the restriction to $U_{\bar e}$ in \eqref{pareto} determines $p$
and the law of $\Theta$. If further  
\begin{equation}\label{27}
 \pk*{\mathfrak W_Z(e)>0}=1,\qquad p<\infty ,
\end{equation}
then $\nu_Z=p\nu_\Theta$ is $\sigma$-finite and shift invariance of
$\nu_Z$ is equivalent to
\begin{equation}\label{29}
 \E*{\mathfrak W_\Theta(h^{-1})
 H\left(\frac{B^h\Theta}{|\Theta(h^{-1})|}\right)}
 =\E*{H(\Theta)}
\end{equation}
for each $h\in\TT$ and every nonnegative measurable $H:E\to[0,\infty]$,
with zero integrand when the weight vanishes.
\end{lemma}

For the normalisation with gauges $|f_i(e)|$ on
$\{\mathfrak W_f(e)>0\}$ see Proposition~3.2 and Corollary~3.3 of
\cite{Hashorva2026Multihomogeneous}. On a regular path space,
\Cref{t54} recovers the full shift-invariant
intensity $\nu_Z$ under \eqref{46} and $p<\infty$, even when
$\mathfrak W_Z(e)$ can vanish.
See \cite{DombryHashorvaSoulier2018,PH2020,BladtHashorvaShevchenko2022,Htilt}
for the corresponding scalar normalisations and changes of measure.

\section{Stochastic continuity and transformations of representers}\label{s3}


\subsection{Stochastic continuity}\label{stoch}

We first transfer continuity under translations from Haar measure
to the intensity. If the functional is homogeneous, the exceptional set
in the resulting convergence statement is scale-invariant, which
allows us to pass to any representer.

\begin{theorem}\label{t37}
Let $\nu\in M(\X)$ be shift-invariant and admit a jointly measurable
representer. Let $W$ be any representer of $\nu$ and let
$F:\X\to\mathbb R$ be measurable.
\begin{enumerate}[\rm(i)]
\item If $F(S_rf)=\gamma(r)F(f)$ for some $\gamma:\G\to(0,\infty)$
and all $r\in\G$, $f\in\X$, then $F(B^tW), t\in\TT$ is
stochastically continuous.
\item If $F\in L^1(\nu)$, then for every $t\in\TT$ we have
\[
 \lim_{s\to t}\int_{\X}|F(B^sf)-F(B^tf)|\nu(df)=0.
\]
\item For $\boldsymbol h\in\TT^q$ with $a(\boldsymbol h)<\infty$,
the process $\prod_{i=1}^q W_i(th_i), {t\in\TT}$ is
$L^1$-continuous.
\end{enumerate}
\end{theorem}

Taking $F(f)=f_i(e)$ in \Cref{t37}(i) and replacing $t$ by $t^{-1}$
yields stochastic continuity of every representer. Part~(ii) applies
also to indicators of sets of finite mass. Taking $h_i=e$ for
$1\le i\le q$ in part~(iii) yields $L^1$-continuity of
$\mathfrak W_W$ when $p<\infty$ and, for $q=1$, of $W$ itself.
See (44) of \cite{Hashorva2026MRV}, \cite{Hashorva2026ShiftGenerated}
for the scalar case on $\mathbb R$, \cite{deHaan,StoevSPA} for
nonnegative spectral processes and \cite{BarndorffNielsenBasseOConnor2011}
for related continuity results.

The $L^1$-continuity in (iii) need not hold coordinatewise. Take
$Z(t)=(A\eu^t,A^{-1}\eu^{-t})$ on $\mathbb R$, where $0<A<\infty$
almost surely and $\E*{A}=\infty$. The intensity is shift-invariant
and the product is identically one, whereas
$\E*{|Z_1(t)-Z_1(s)|}=\infty$ for $s\ne t$.

Under the assumptions of \Cref{t37}, if one representer admits a
continuous modification, then every representer does. Fix a compatible
metric on $\TT$ and a countable dense set $D$. The given representer
agrees with its continuous modification on $D$ almost surely and hence
is uniformly continuous on each $D\cap C_n$ with $C_n$ as in
Section~\ref{s2}. The set $A$ of paths failing this uniform continuity
condition is measurable by countability and scale-invariant. Hence
\eqref{11} yields $\nu(A)=0$ and $\pk*{W\in A}=0$ for every representer
$W$. Since the interiors of the $C_n$ cover $\TT$, on $\{W\notin A\}$
we can extend $W|_D$ continuously to $\TT$. We take the zero path on
$\{W\in A\}$. At each fixed $t\in\TT$ the extension is measurable by
taking limits along $D$ and equals $W(t)$ almost surely by stochastic
continuity.

\subsection{Logarithmic representations}

If $Z=\eu^X$ satisfies \eqref{27}, the logarithm of $\Theta$
has the law of $X-X(e)$ under $\Pp_e$ by \eqref{28}.
In this subsection we consider the case $X(e)=0$ almost surely.
Then $p=1$ and $\Theta\stackrel d=Z$.
Set $(\Delta_hx)(t)=x(ht)-x(h)$. By \eqref{29} at $h^{-1}$, the intensity
$\nu_Z$ is shift-invariant if and only if
\begin{equation}\label{logtilt}
 \E*{\eu^{\langle\mathbf1,X(h)\rangle}G(\Delta_hX)}=\E*{G(X)}
\end{equation}
for every $h\in\TT$ and every nonnegative measurable $G$ on $\X$.
We use the coordinatewise logarithm extended measurably off
$(0,\infty)$ and exponentiation for the converse.

On $\mathbb R$ we call $Z=\eu^X$ log-L\'evy when
\begin{equation}\label{32}
 X(t)=
 \begin{cases}
 L^+(t),&t\ge0,\\
 -L^-((-t)-),&t<0,
 \end{cases}
\end{equation}
where $L^+$ and $L^-$ are independent $\mathbb R^q$-valued
L\'evy processes starting at zero. The coordinates of either
process may be dependent. The left limit makes $X$ c\`adl\`ag. The following
criterion is the vector version of the scalar duality in
 \cite[Section~1.2]{EngelkeKabluchko2015Levy}.

\begin{lemma}\label{t35}
The intensity $\nu_Z$ in \eqref{32} is shift-invariant if and only if
\begin{equation}\label{33}
 \pk*{L^-(1)\in dx}=\eu^{\langle\mathbf1,x\rangle}\pk*{L^+(1)\in dx}.
\end{equation}
\end{lemma}

Given a vector L\'evy process $L$ with
$\E*{\eu^{\langle\mathbf1,L(1)\rangle}}<\infty$ we may take
$L^+(t)=L(t)-bt$ with
$\langle\mathbf1,b\rangle=\log\E*{\eu^{\langle\mathbf1,L(1)\rangle}}$
and an independent $L^-$ with the Esscher law of $L^+$.

\section{Gaussian systems and finite mixtures}\label{s4}
We shall first consider a continuous Gaussian field $X$ and call
$Z=\eu^X$ log-Gaussian. Below we set $m(t)=\E*{X(t)}$,
$\Sigma(s,t)=\operatorname{Cov}(X(s),X(t))$ and
$\Gamma(s,t)=\operatorname{Var}(X(t)-X(s))$ for the mean,
covariance and matrix variogram, respectively. Note in passing that the moments $a(\boldsymbol t)$
of Section~\ref{tilt} are finite. In fact, $m$ is continuous and hence
bounded on each compact $K$. By \cite{Fernique1970} applied to $X-m$
on $K$, $\eu^{q\sup_{t\in K}\|X(t)\|}$ is integrable. This bounds
$\prod_{i=1}^q\rho_{K,i}(Z)$ and yields \eqref{21}.

\subsection{Gaussian stationarity and identification from two or three times}\label{gaussian}
In this subsection we equip $\C=C(\TT,\mathbb R^q)$ with its
compact-open Borel $\sigma$-field.

\begin{lemma}\label{gausstilt}
Under $\Pp_u$ the field $X^u(t)=X(t)-X(u)$ is Gaussian with mean
and covariance
\begin{align*}
 m^u(t)&=m(t)-m(u)+(\Sigma(t,u)-\Sigma(u,u))\mathbf1,\\
 C^u(s,t)&=\Sigma(s,t)-\Sigma(s,u)-\Sigma(u,t)+\Sigma(u,u).
\end{align*}
For any fixed $u$, $a(\bar u)$, $m^u$ and $C^u$ determine
$\nu_Z$ and conversely. The system is stationary if and only if 
these three quantities are invariant under simultaneous left
translation of all time arguments, including $u$.
\end{lemma}

In the special case $X(e)=0$ almost surely, set
$b(t)=m(t)+\tfrac12\Sigma(t,t)\mathbf1$. Since
$a(\bar u)=\eu^{\langle b(u),\mathbf1\rangle}$, the criterion
reduces to $\langle b(u),\mathbf1\rangle=0$ for every $u$ and
\begin{align}
 \Sigma(hs,ht)-\Sigma(hs,h)-\Sigma(h,ht)+\Sigma(h,h)
   &=\Sigma(s,t),\label{37}\\
 b(t)-b(s)+\tfrac12\bigl(\Sigma(t,s)-\Sigma(s,t)\bigr)\mathbf1
   &=b(s^{-1}t)\label{38}
\end{align}
for all $h,s,t\in\TT$. The first identity says that
$C^h(hs,ht)=\Sigma(s,t)$. Substituting
$\Sigma(s^{-1}t,s^{-1}t)=C^s(t,t)$ in $m^s(t)=m(s^{-1}t)$
yields the second.

To determine $\nu_Z$ in Q2, it suffices by \Cref{gausstilt} to recover
$a(\bar u)$, $m^u$ and $C^u$ from void probabilities.
The cylinders of Section~\ref{tilt} satisfy
$-\log\pk*{\Pi_{\nu_Z}(U_{\boldsymbol t})=0}=a(\boldsymbol t)$.
Write $\bar u_i(t)$ for $\bar u$ with entry $i$ replaced by $t$
and $\bar u_{ij}(s,t)$ for $\bar u$ with entries $i$ and $j$ ($i\ne j$)
replaced by $s,t$, respectively.

Observing coordinate $i$ at $t$ and all others at $u$ yields
\[
 \log\frac{a(\bar u_i(t))}{a(\bar u)}
 =m_i^u(t)+\tfrac12 C^u_{ii}(t,t).
\]
In order to separate the mean and variance, we also allow the same particle
to exceed one in coordinate $i$ at either $u$ or $t$, with all other
coordinates exceeding one at $u$. The negative logarithm of the
corresponding void probability is
\[
 L_i^u(t):=\nu_Z(U_{\bar u}\cup U_{\bar u_i(t)})
 =a(\bar u)\mathbb E_u\{\max(1,\eu^{X_i^u(t)})\}.
\]
The ratios $a(\bar u_i(t))/a(\bar u)$ and $L_i^u(t)/a(\bar u)$
determine $m_i^u(t)$ and $C^u_{ii}(t,t)$, as shown in the proof of
\Cref{t46}.

When $i\ne j$, we have $\mathbb E_u\{\eu^{X_i^u(s)+X_j^u(t)}\}
=a(\bar u_{ij}(s,t))/a(\bar u)$. By \Cref{gausstilt},
subtracting the marginal log moments yields
\begin{equation}\label{66}
 C^u_{ij}(s,t)=\log
 \frac{a(\bar u)a(\bar u_{ij}(s,t))}
      {a(\bar u_i(s))a(\bar u_j(t))}.
\end{equation}
Applying the same calculation to $X_i^u(s)$ and the sum of
$X_j^u(t)$ over $1\le j\le q$, $j\ne i$, we obtain from the
two-time observations alone
\begin{equation}\label{rows}
 \sum_{\substack{1\le j\le q\\j\ne i}}C^u_{ij}(s,t)=
 \log\frac{a(\bar u)a(\bar t_i(s))}
 {a(\bar u_i(s))a(\bar t_i(u))}.
\end{equation}
Thus two times determine the off-diagonal row sums. The question
is how many individual entries we need to observe at three times
to recover all the others.

\begin{theorem}\label{t46}
Let $\mathcal O$ be a set of unordered pairs of distinct indices
in $\{1,\ldots,q\}$. At times $u,s,t\in\TT$ we observe
\[
 a(\bar u),\quad a(\bar u_i(t)),\quad L_i^u(t)
 \quad(1\le i\le q),\qquad
 a(\bar u_{ij}(s,t))\quad(i<j,\ \{i,j\}\notin\mathcal O).
\]
If $\mathcal O$ is a forest, these observations determine
$\nu_Z$ within the log-Gaussian class. Stationarity is then equivalent
to their invariance under common left translations of the times.

If $\mathcal O$ contains a cycle, even on $\mathbb R$ these
observations together with all two-time particle laws need not
determine stationarity.
\end{theorem}

Next, set $K_\nu(\boldsymbol s,\boldsymbol t)=
\nu(U_{\boldsymbol s}\cap U_{\boldsymbol t})$ for
$\boldsymbol s,\boldsymbol t\in\TT^q$. See
\cite[Corollary~4.2 and Example~4.3]{Hashorva2026Multihomogeneous}
for details on this overlap kernel.

\begin{corollary}\label{overlap}
In the log-Gaussian class the following assertions hold.
\begin{enumerate}[\rm(i)]
\item $K_\nu$ determines $\nu=\nu_Z$. In particular, the Poisson
system is stationary if and only if $K_\nu$ is invariant under
common left translations.
\item In the last family of observations in \Cref{t46} the minimum
number of retained pairs sufficient in general is $\binom{q-1}{2}$.
To identify the system it suffices to fix $u=e$ in that family.
\item For $q\le2$ the two-time particle laws determine the system.
\item If two systems agree at every pair of times, their matrices
$C^u(s,t)$ can differ only by a skew-symmetric matrix with zero row sums.
\end{enumerate}
\end{corollary}

\begin{example}\label{tskew}
Let $q\ge3$ and $\TT=\mathbb R$. Take a skew-symmetric matrix $J$
with $J_{12}=J_{23}=J_{31}=\varepsilon>0$ and $J_{ij}=0$ if
$\max(i,j)>3$. Then $J\mathbf1=0$. Choose $\varepsilon$ so that
$\|J\|_{\rm op}<1$. For $(\alpha,\beta)\in\{(0,0),(1,0),(0,1)\}$
take independent centred Gaussian vectors $G_1,G_3,G_4$ with
covariance matrices $I_q,I_q,I_q-(\alpha^2+\beta^2)JJ^\top$,
respectively. Set $G_2=J(\alpha G_1+\beta G_3)+G_4$. Thus $G_2$ is
standard Gaussian with $\operatorname{Cov}(G_2,G_1)=\alpha J$ and
$\operatorname{Cov}(G_2,G_3)=\beta J$. Set
\[
 v(t)=2-2\cos t+t^2,\qquad
 X(t)=(\cos t-1)G_1+\sin t\,G_2+tG_3-\tfrac12v(t)\mathbf1 .
\]
Direct calculation yields
\begin{align*}
 \Sigma(s,t)&=\tfrac12\bigl(v(s)+v(t)-v(t-s)\bigr)I_q+k(s,t)J,\\
 k(s,t)&=\alpha\bigl(\sin(s-t)-\sin s+\sin t\bigr)
          +\beta(t\sin s-s\sin t).
\end{align*}
Since $J\mathbf1=0$, \Cref{gausstilt} yields
\[
 a(\bar u)=1,\qquad m^u(t)=-\tfrac12v(t-u)\mathbf1,\qquad
 \Gamma(u,t)=v(t-u)I_q .
\]
All three systems therefore have the same laws at every pair of
times. Since $a(\bar u_i(t))=1$, \eqref{66} yields
\begin{align*}
 \log a(\pi/2,\pi,0,\ldots,0)&=(-2\alpha+\pi\beta)\varepsilon,\\
 \log a(3\pi/2,2\pi,\pi,\ldots,\pi)&=(-2\alpha-\pi\beta)\varepsilon .
\end{align*}
When $\beta=0$, the process $\cos t\,G_1+\sin t\,G_2$ is stationary
and independent of $G_3$. Hence \eqref{37} holds, and \eqref{38}
follows from $b=0$ and $J\mathbf1=0$. The two stationary systems are
distinct. The coordinates of $X$ are independent for $(0,0)$,
whereas $\Sigma_{12}(\pi/2,\pi)=-2\varepsilon$ for $(1,0)$.
With $(\alpha,\beta)=(0,1)$ the displayed values differ under translation by $\pi$,
which rules out stationarity.
\end{example}

In Theorem~4.4 of \cite{MolchanovSPA} take the exponential parameter
$\mathbf1$ and $X(0)=0$. There wide-sense stationary increments of
the centred process mean that $\Gamma(u,t)$ depends only on $t-u$.
Absorbing the constant in (4.6) there into $b$, we obtain $b(0)=0$
and $b(t)\perp\mathbf1$. Evaluating (4.7) there at $(0,t-u)$ yields
\eqref{38}. Hence $a(\bar u)=1$ and $m^u(t)=m(t-u)$, which implies
translation invariance of the two-time laws. By \Cref{t46} this suffices
when $q\le2$. In dimensions $q\ge3$ the joint increment covariance in \eqref{37}
requires a separate condition. In \Cref{tskew} the choice
$(\alpha,\beta)=(0,1)$ satisfies the variogram condition and
(4.6)--(4.7) of \cite{MolchanovSPA} with $b=c=0$, but fails \eqref{37}.
Adding \eqref{37} restores sufficiency in this setting.

\subsection{Finite mixtures}
Let $Z$ have a mixture of the laws $P_k=\Law(Z_k)$ with positive
weights $w_k$ summing to one. We have
\begin{equation}\label{34}
 \Law(Z)=\sum_{k=1}^n w_kP_k,\qquad
 \nu_Z=\sum_{k=1}^n w_k\nu_{Z_k}.
\end{equation}
All components share $\vartheta$. We ask when
\begin{equation}\label{35}
 \Pi_{\nu_Z}\text{ is stationary}
 \quad\Longleftrightarrow\quad
 \Pi_{\nu_{Z_k}}\text{ is stationary for }k=1,\ldots,n.
\end{equation}

Besides the log-Gaussian processes of Section~\ref{gaussian}, on
$\mathbb R$ we allow log-L\'evy components \eqref{32} and use the
cylindrical $\sigma$-field on $D(\mathbb R,\mathbb R^q)$. We do not
assume \eqref{33}. All components satisfy \eqref{27}, by Gaussian
integrability or the unit anchor in \eqref{32}.

Set $\mu_k=w_k\nu_{Z_k}$ for $1\le k\le n$. We normalise the
log-Gaussian components at $e$ and merge equal laws. Under stationarity,
Gaussian identifiability forces shifts to permute the resulting
weighted intensities. The permutation varies continuously with the shift.
To distinguish the L\'evy components with jumps we use empirical
frequencies of paired increments on the two half-lines.

\begin{theorem}\label{t41}
Consider the mixture in \eqref{34}.
\begin{enumerate}[\rm(i)]
\item Suppose the $Z_k$ are log-Gaussian with $Z_k(e)=\mathbf1$
almost surely and the $P_k$ are distinct. On any $\TT$, the system
$\Pi_{\nu_Z}$ is stationary if and only if for each $h\in\TT$
there is a permutation $\varpi_h$ of $\{1,\ldots,n\}$ such that
\begin{equation}\label{36}
 (B^h)_\#\mu_k=\mu_{\varpi_h(k)},\qquad 1\le k\le n .
\end{equation}
The permutation is then unique and $h\mapsto\varpi_h$ is a continuous
homomorphism into the discrete permutation group.
In particular, \eqref{35} holds on connected groups.
\item For arbitrary log-Gaussian $Z_k$, \eqref{19} holds and
\eqref{35} holds on connected groups. On any $\TT$ the criterion
in {\rm(i)} applies after replacing each $P_k$ by the law in
\eqref{28}, changing the weights to
\[
 \widetilde w_k=\frac{w_k\gamma_k}{\sum_{j=1}^n w_j\gamma_j},
  \qquad \gamma_k=p_{Z_k}(e),
\]
and merging equal laws of the normalised marks by adding their new weights.
The permutations in \eqref{36} act on the resulting weighted intensities.
\item On $\mathbb R$, \eqref{35} holds if each $Z_k$ is
log-Gaussian or log-L\'evy.
\end{enumerate}
\end{theorem}

In {\rm(iii)} even a stationary log-L\'evy system may fail \eqref{19}.
Indeed, in \eqref{32} take $q=2$ and $L^\pm=(Y^\pm,-Y^\pm)$,
where $Y^+,Y^-$ are independent copies of a compound Poisson
subordinator $Y$ with $\E*{\eu^{Y(1)}}=\infty$.
Then \eqref{33} holds since the coordinate sum vanishes, whereas
$\prod_{i=1}^2\sup_{t\in[0,1]}Z_i(t)=\eu^{Y^+(1)}$.
By \Cref{t41}(iii) and \Cref{t35}, a finite mixture of log-L\'evy
systems on $\mathbb R$ is stationary if and only if
\eqref{33} holds for each component.

The next two examples show the roles of connectedness of $\TT$ and
finiteness of the mixture in \Cref{t41}.

\begin{example}\label{t43}
On $\TT=\mathbb Z/2\mathbb Z$ take $q=1$, $Z_k(0)=1$,
and $\log Z_k(1)$ normal with variance $2$ and means $0,-2$
for $k=1,2$, respectively. The exponential tilt adds $2$ to each
mean and reanchoring negates the log value at $1$. Thus
$(B^1)_\#\nu_{Z_1}=\eu\nu_{Z_2}$ and
$(B^1)_\#\nu_{Z_2}=\eu^{-1}\nu_{Z_1}$.
The law $(P_1+\eu P_2)/(1+\eu)$ satisfies \eqref{36}
with the transposition at $1$, although neither component
intensity is stationary.
 
\end{example}

\begin{example}\label{t44}
Finiteness of the mixture in \Cref{t41} is essential even for
$q=1$ on $\mathbb R$. We first show that there are $w_j>0$,
$m_j\in\mathbb R$ and $0<s_j<1$, $j\ge1$, such that
\begin{equation}\label{cmix}
 N(0,1)=\sum_{j=1}^\infty w_j N(m_j,s_j^2),\qquad
 \sum_{j=1}^\infty w_j=1 .
\end{equation}
Let $\phi_b$ denote the $N(0,b^2)$ density for $b>0$ and set
$\psi_b(x)=\sum_{k\in\mathbb Z}\phi_b(x-k)$. This series converges
uniformly on $[0,1]$ by the Gaussian tail bound. For any strictly
positive continuous $1$-periodic function $r$ and standard normal $G$
we have
\[
 \int_0^1 r(u)\psi_b(x-u)du=\E*{r(x-bG)}
 \longrightarrow r(x),\qquad b\downarrow0,
\]
uniformly in $x$ by uniform continuity and boundedness.
Choosing $b$ small and approximating half the integral by a Riemann
sum, uniformly for $x\in[0,1]$, we obtain a finite positive linear
combination $g$ of translates of $\psi_b$ with
$\|g-r/2\|_\infty<\min_{x\in[0,1]}r(x)/4$.
Starting with $r=1$ and successively replacing $r$ by $r-g$, we
have $r/4\le r-g\le3r/4$ at each step. The remainder therefore
converges uniformly to zero.

Expanding each $\psi_b$, we have expressed unity as a countable
positive sum of translates of Gaussian densities. Multiplication
by $\phi_1$ and completion of the square yield \eqref{cmix}, since
\[
 \phi_1(x)\phi_b(x-y)
 =\phi_{\sqrt{1+b^2}}(y)
  \phi_{b/\sqrt{1+b^2}}\left(x-\frac{y}{1+b^2}\right)
\]
and the weights sum to one by Tonelli's theorem.

Now let $Z(t)=\eu^{tG-t^2/2}$ and
$Z_j(t)=\eu^{tG_j-t^2/2}$ with $G_j\sim N(m_j,s_j^2)$.
By \eqref{cmix}, $\Law(Z)=\sum_{j=1}^\infty w_j\Law(Z_j)$.
Under the tilt by $Z(h)$, $G-h$ is standard normal and
$Z(t+h)/Z(h)=\eu^{t(G-h)-t^2/2}$. Hence \eqref{logtilt} yields
stationarity of the mixture system. For each $j\ge1$, we have
\[
 \nu_{Z_j}\{f:f(t)>1\}=\E*{Z_j(t)}
 =\eu^{m_jt-(1-s_j^2)t^2/2}\longrightarrow0,\qquad |t|\to\infty,
\]
whereas $\E*{Z(t)}=1$ for every $t$. Thus no component system is stationary and infinitely many
distinct laws remain after merging equal ones. All marks have smooth
paths and $\sup_{|t|\le T}Z(t)\le\eu^{T|G|}$ yields \eqref{21} for
the mixture.
\end{example}

\section{Stationary systems from product clusters}\label{s5}
Let $\C$ be a regular path space. We first construct stationary Poisson
systems from $\C$-valued random elements $Q$. To study the converse
we use
\begin{equation}\label{40}
 \mathcal S_\Pi(f)=\int_{\TT}\mathfrak W_f(t)\lambda(dt), \qquad f\in\C.
\end{equation}
Joint evaluation makes this integral measurable. It is shift-invariant
and scales by $\chi(r)$ under $S_r$.

\begin{definition}\label{t51}
A $\C$-valued random element $Q$ is a product cluster field if
\eqref{17} holds with $Z=Q$ and for every tuple $\boldsymbol K$
as in Section~\ref{cylinders} we have
\begin{equation}\label{41}
 \Lambda_{\boldsymbol K}(Q)
 =\int_{\TT}\E*{\prod_{i=1}^q\rho_{K_i,i}(B^vQ)}\lambda(dv)<\infty.
\end{equation}
It suffices to check \eqref{41} for $K_1=\cdots=K_q$, by monotonicity
with respect to each $K_i$.
\end{definition}

Given a $\C$-valued random element $Q$, define
\begin{equation}\label{42}
 \nu_Q^{\rm cl}(A)=
 \int_{\TT}\E*{\int_\G\1_{\{S_rB^vQ\in A\}}\vartheta(dr)}\lambda(dv),
 \qquad A\in\EC .
\end{equation}
From a Poisson random measure with atoms $(V_j,\widetilde R_j,Q_j)$ and
intensity $\lambda\otimes\vartheta\otimes\Law(Q)$ we obtain
\begin{equation}\label{43}
 \Pi_Q^{\rm cl}=\sum_{j=1}^\infty\delta_{S_{\widetilde R_j}B^{V_j}Q_j}.
\end{equation}

\begin{remark}\label{t53}
If $N$ is independent of $Q$ with strictly positive density $p_N$
relative to $\lambda$, we have
\begin{equation}\label{45}
 Z^{Q,N}=p_N(N)^{-1/q}B^NQ,\qquad
 \nu_{Z^{Q,N}}=\nu_Q^{\rm cl},
\end{equation}
where $\nu_{Z^{Q,N}}$ is shift-invariant. 
Conditional on $N=v$, the common scaling multiplies the intensity
by $1/p_N(v)$, cancelling the density of $N$. Thus \eqref{45} holds
even if \eqref{41} fails or $\mathcal S_\Pi(Q)=0$. See (1.8) of
\cite{hashorva2025cluster} for the scalar construction.
\end{remark}

\begin{lemma}\label{t52}
For every $\C$-valued random element $Q$, the system $\Pi_Q^{\rm cl}$
is stationary with intensity $\nu_Q^{\rm cl}$ and
\begin{equation}\label{44}
 \nu_Q^{\rm cl}(U_{\boldsymbol K,\varepsilon})
 =\chi(\varepsilon)^{-1}\Lambda_{\boldsymbol K}(Q).
\end{equation}
Moreover, $Q$ is a product cluster field if and only if
$\nu_Q^{\rm cl}\in M_\sigma(\C)$ and \eqref{19} holds.
\end{lemma}

Conversely, to recover a cluster representation from $Z$, we
average over shifts using the probability density
$\mathfrak W_Z(t)/\mathcal S_\Pi(Z)$ relative to $\lambda$.
This normalisation requires
\begin{equation}\label{46}
 \pk*{0<\mathcal S_\Pi(Z)<\infty}=1 .
\end{equation}

When $0<p<\infty$, we use the tilt in \eqref{28} and define
\begin{equation}\label{47}
 Q^{\rm com}=\left(\frac{p}{\mathcal S_\Pi(Z)}\right)^{1/q}Z
\end{equation}
on the event in \eqref{46}, taking $Q^{\rm com}=Z$ elsewhere.

\begin{proposition}\label{t54}
Let $Z$ be $\C$-valued and let $p$ be as in \eqref{pZ}.
Suppose $\nu_Z$ is shift-invariant, $p<\infty$ and \eqref{46} holds.
Then $p>0$ and both $\nu_Z$ and $\nu_{\mathfrak W_Z}$ are
$\sigma$-finite. The product $\mathfrak W_Z$ generates a stationary
system on the scalar cylindrical space with
$\nu_{\mathfrak W_Z}\{g:g(e)>1\}=p$.
With the law of $Q^{\rm com}$ taken under $\Pp^*$,
\begin{equation}\label{48}
 \mathcal S_\Pi(Q^{\rm com})=p\quad\text{almost surely},\qquad
 \nu_{Q^{\rm com}}^{\rm cl}=\nu_Z .
\end{equation}
Moreover, $Q^{\rm com}$ is a product cluster field if and only if
$\nu_Z$ satisfies \eqref{19}.
\end{proposition}

By \eqref{11}, condition \eqref{46} depends only on $\nu_Z$ and
allows a coordinate to vanish at $e$ with positive probability.
The normalisation in \eqref{28} fixes all $q$ scales.
In \eqref{47} only their product is fixed, hence rescaling by
$c\in\ker\chi$ preserves both $\nu_Z$ and the tilt.

Suppose that the log-L\'evy marks satisfy \eqref{33}. Then \eqref{46}
holds if and only if $\pk*{\mathfrak W_Z(1)\ne1}>0$. Put
$M_\pm(t)=\eu^{\pm\langle\mathbf1,L^\pm(t)\rangle}$, $t\ge0$.
By \eqref{33} and stationary independent increments,
$\E*{M_\pm(t)}=1$ and $\E*{\sqrt{M_\pm(t)}}=\rho^t$, where
$\rho=\E*{\sqrt{\mathfrak W_Z(1)}}\le1$.
By strict concavity, $\rho=1$ if and only if $\mathfrak W_Z(1)=1$
almost surely. In this case the same argument at each $t$ and right
continuity yield $M_\pm\equiv1$ almost surely. If $\rho<1$, the
nonnegative martingales $\rho^{-t}\sqrt{M_\pm(t)}$ converge almost
surely to finite limits. Hence $M_\pm(t)=O(\rho^{2t})$ almost surely
as $t\to\infty$, which yields \eqref{46} since the left limits in
\eqref{32} do not affect the integral.

\begin{example}\label{t55}
Take Lebesgue measure on $\mathbb R$.
Let $q=2$, $g(t)=(1-|t|)_+$ and $Q(t)=(g(t),cg(t)+Ug(t-3))$,
where $c\ge0$ and $0<U<\infty$ almost surely. Set $\nu=\nu_Q^{\rm cl}$.
Since $g$ and $g(\cdot-3)$ have disjoint supports, $U$ has no effect
on simultaneous exceedances. For $T\ge0$, \eqref{42} and \eqref{44} yield
\[
 \mathcal S_\Pi(Q)=a(0,0)=\frac{2c}{3},\qquad
 H^\nu([0,T])=c\left(T+\frac23\right),\qquad
 a(0,3)=\frac23\E*{U},
\]
where the last identity follows from $Q_1(t)Q_2(t+3)=Ug(t)^2$.

When $c=0$ and $U=1$, $Q$ is a product cluster field with $a(0,3)>0$,
yet no particle can exceed both levels simultaneously. See also
Example~4.1 of \cite{Hashorva2026MRV}.
If $c>0$, $Z^{Q,N}$ in \eqref{45} satisfies \eqref{46} and
$H^\nu(K)<\infty$ for every compact $K$. If $\E*{U}=\infty$,
then $a(0,3)=\infty$ rules out \eqref{19} already for $K=\{0,3\}$.

When $c=0$, conditioning on $U$ and rescaling the second
coordinate in \eqref{42} yield
$\nu(B)=\E*{U\nu_{Q_0}^{\rm cl}(B)}$ for every measurable $B$,
where $Q_0(t)=(g(t),g(t-3))$.
Consequently, if $\E*{U}=\infty$, then $\nu$ is not
$\sigma$-finite for $c=0$, whereas it is $\sigma$-finite for
every $c>0$ by \Cref{t54}.
\end{example}

\section{Beyond Poisson}\label{ind}

Let $\mathcal N$ be a random counting measure on $\X$ with intensity
$\nu$ as in \Cref{t37}. Campbell's formula \cite{LastPenrose2018}
and \Cref{t37}(ii) yield for $F\in L^1(\nu)$ and $t\in\TT$
\begin{equation}\label{shiftL}
 \lim_{s\to t}\E*{\int_{\X}|F(B^sf)-F(B^tf)|\mathcal N(df)}=0 .
\end{equation}
Likewise, the identification of $\nu_Z$ in \Cref{t46} and its
representation in \Cref{t54} concern the intensity alone.

\subsection{Independent marks}
Shift invariance of the intensity alone need no longer imply
stationarity, as illustrated in \Cref{lines}.

\begin{theorem}\label{indep}
Let $\Xi=\sum_{j\in I}\delta_{R_j}$ be a point process
on $\G$ with intensity $\vartheta$, counting points with their
multiplicities. Independently of $\Xi$ we take independent copies
$Z^{(j)}$ of a jointly measurable $\G$-valued field $Z$ on $\TT$
with $Z(e)=\mathbf1$ almost surely. We set
\[
 \mathcal N=\sum_{j\in I}\delta_{S_{R_j}Z^{(j)}},\qquad
 \Xi_t=\sum_{j\in I}\delta_{R_j\od Z^{(j)}(t)},\qquad t\in\TT .
\]
The particle system $\mathcal N$ is stationary if and only if
$\nu_Z$ is shift-invariant and $\Xi_t\stackrel d=\Xi$ for every
$t\in\TT$. It suffices to check $\Xi_t\stackrel d=\Xi$ for $t$ in a set
generating a dense subgroup of $\TT$.
\end{theorem}

Here $\mathcal N_{(e)}=\Xi_e=\Xi$ and $\mathcal N$ has intensity $\nu_Z$.
The cylinders $\{f:f(e)>\mathbf1/m\}$, $m\ge1$, have masses $m^q$
and cover $\nu_Z$-almost every path. Thus \Cref{finitecyl} applies.
If $\Xi$ is simple, we may take $\boldsymbol v=(e)$ and test
stationarity by the void probabilities in \Cref{finitecyl}(iii).

With general initial points, normalising at $e$ as in \eqref{28}
and scaling by $p^{1/q}$ under \eqref{27} preserves the intensity
but may change the system law. To recover independence after a
shift we iterate the displacement with fresh copies of $Z$ and
use their exchangeability.

\begin{example}\label{lines}
Let $q=2$, $\TT=\mathbb R$ and $Z(t)=(\eu^{tG},\eu^{-tG})$ with
$G$ standard normal. In the coordinates
\[
 x=\log r_1,\qquad y=(r_1r_2)^{-1},\qquad
 (r_1,r_2)=(\eu^x,\eu^{-x}/y)
\]
we have $\vartheta(dr)=dx dy$ on $\mathbb R\times(0,\infty)$.
A particle moves from $(x,y)$ to $(x+tG,y)$. At each fixed velocity
this translation preserves $dx\,dy$, so $\nu_Z$ is shift-invariant.
We construct two initial configurations of intensity $dx dy$, using
independent standard normal velocities for the particles in both cases.
All Poisson processes below have unit rate.

\textup{(i)} On the positive half-line we take the points of a Poisson
process as the ordinates $y$ of horizontal lines. Conditionally on
these ordinates we place independent Poisson processes on the lines. At each fixed
$t$ the independent displacements $tG$ preserve the conditional law
on every line. Hence $\Xi_t\stackrel d=\Xi$ and \Cref{indep} implies
stationarity. Almost surely infinitely many particles share the same product
$r_1r_2$, an event of probability zero for Poisson points of intensity
$\vartheta$.

\textup{(ii)} Instead we take the points of a Poisson process on $\mathbb R$
as the abscissae $x$ of vertical half-lines and place independent
Poisson processes on these half-lines. At time zero infinitely many particles share the same first
coordinate. At each fixed $t\ne0$, conditionally on $\Xi$, the first
coordinates are almost surely all distinct by independence and
continuity of the Gaussian laws. Thus the system is not stationary.

The two systems have the same trajectory intensity. Their laws are
also invariant under $S_r$ for every $r=(c,1/c)\in\ker\chi$, since
this amounts to translating $x$ by $\log c$ on every trajectory.
\end{example}

\subsection{Independent cluster fields for log-Gaussian marks}\label{gausscl}

We return to Q3. Given a continuous $\G$-valued field $Q$, we seek a
representation
\begin{equation}\label{clind}
 \mathcal N\stackrel d=\sum_{j\in J}\delta_{S_{\widetilde R_j}B^{V_j}Q_j},
 \qquad \mathcal M=\sum_{j\in J}\delta_{(V_j,\widetilde R_j)},
\end{equation}
where $\mathcal M$ has intensity $\lambda\otimes\vartheta$ and is
stationary in its first coordinate. The $Q_j$ are independent copies
of $Q$, independent of $\mathcal M$. The system on the right is
stationary with intensity $\nu_Q^{\rm cl}$ for any such $\mathcal M$,
since $B^hS_rB^vQ=S_rB^{hv}Q$. Thus $\nu_Q^{\rm cl}=\nu_Z$ is
necessary and, for Poisson $\Xi$, sufficient by \Cref{t52}.
We require the same law of $Q$ for all stationary systems of \Cref{indep}
with given $Z$, allowing $\mathcal M$ to depend on the law of $\Xi$.

With log-Gaussian marks we can replace the common power $1/q$ in
\eqref{47} by the regression coefficients of the logarithms on their sum.

\begin{theorem}\label{gcluster}
Let $\TT=\mathbb R$ with Lebesgue measure and $Z=\eu^X$ for a
continuous Gaussian process $X$ with $X(0)=0$ almost surely.
A stationary system of \Cref{indep} with marks $Z$ admits
\eqref{clind} for some continuous $\G$-valued $Q$ if and only if
\eqref{46} holds.

In this case, put $L(t)=\mathbf1^\top X(t)$ and fix any $h\ne0$.
Then $\operatorname{Var}(L(h))>0$ and the regression coefficients
\begin{equation}\label{regpower}
 \alpha_i=\frac{\operatorname{Cov}(X_i(h),L(h))}{\operatorname{Var}(L(h))}
 =\frac{(\Gamma(0,h)\mathbf1)_i}{\mathbf1^\top\Gamma(0,h)\mathbf1},
 \qquad 1\le i\le q ,
\end{equation}
satisfy $\mathbf1^\top\alpha=1$. We may take $Q=Q^{(\alpha)}$ in
\eqref{clind}, where
\begin{equation}\label{clpow}
 Q_i^{(\alpha)}(t)=Z_i(t)\mathcal S_\Pi(Z)^{-\alpha_i},
 \qquad t\in\mathbb R,\quad 1\le i\le q .
\end{equation}
\end{theorem}

Since $Z(0)=\mathbf1$, the two-time intensity at $0,h$ determines
the law of $Z(h)$ by \eqref{pareto} and hence the powers in
\eqref{regpower}, even when two times do not determine $\nu_Z$ in Q2.

\begin{example}\label{twoneg}
Let $q=2$, take a standard normal $G$ and set
\[
 Y(t)=\eu^{\sqrt2 tG-t^2},\qquad Z(t)=(Y(t)^2,Y(t)^{-1}).
\]
In the coordinates $x=r_1r_2$, $y=r_1/x^2$ we have
\[
 (r_1,r_2)=(x^2y,x^{-1}/y),\qquad
 \vartheta(dr)=x^{-2}dx\frac{dy}{y}.
\]
We take Poisson layers $y$ of intensity $dy/y$ and on each layer
an independent Poisson process of points $x$ of intensity $x^{-2}dx$.
Each point has its own independent $G$. The action of $\ker\chi$
rescales all layers by the same factor and hence preserves the law.

At time $t$ the particle has product $xY(t)$ and layer $y$.
On each layer the change of variables $v=G/\sqrt2$,
$s=x\sqrt\pi\eu^{v^2}$ transforms the marked intensity into
$dv s^{-2}ds$ and yields
\[
 xY(t)=s g(t-v),\qquad g(t)=\pi^{-1/2}\eu^{-t^2}.
\]
Thus \eqref{clind} holds with centres $v$, scales
$(s^2y,s^{-1}/y)$ and deterministic shape $(g^2,1/g)$, proving
stationarity. Here
\[
 \mathcal S_\Pi(Z)=\sqrt\pi\eu^{G^2/2},\qquad
 \Gamma(0,h)=2h^2\beta\beta^\top,\qquad \beta=(2,-1)^\top .
\]
The field $Q^{(\beta)}$ is a translate of $(g^2,1/g)$ by $G/\sqrt2$.
Independent translations of the centres preserve the conditional
Poisson law on each layer.

For $\alpha=(a,1-a)^\top$ the layer of $Q^{(\alpha)}$ equals
$\mathcal S_\Pi(Z)^{2-a}$ at every time. If $a\ne2$, this law is
diffuse. Conditionally on $\mathcal M$, each scale in \eqref{clind}
multiplies an independent layer by a fixed positive factor. Almost
surely all layers would then be distinct. In our system infinitely
many particles share each layer, forcing the powers $(2,-1)$.
\end{example}

\section{The maximal index}\label{s6}

Let $\TT$ be unimodular. We use $\C=C(\TT,\mathbb R^q)$ or, on
$\mathbb R$, also $\C=D(\mathbb R,\mathbb R^q)$ with the trace
$\sigma$-field. Write $|F|=\lambda(F)$. If $\TT$ is also amenable,
its $\sigma$-compactness ensures the existence of compact left
F{\o}lner sets $L_n$ of positive measure, see Definition~5.5 and
Remark~5.6 of \cite{PogorzelskiRichardStrungaru2022}. For every
compact $C$ containing $e$ we have
$|C^{-1}L_n\triangle L_n|/|L_n|\to0$. Since inversion preserves
Haar measure by unimodularity, $K_n=L_n^{-1}$ satisfy
\begin{equation}\label{50}
 \lim_{n\to\infty}\frac{|K_nC|}{|K_n|}=1
 \qquad\text{for every compact }C\text{ containing }e.
\end{equation}

Given $y\in\G$, let $E_y(f)=\{t:f(t)>y\}$. Write
$A=\{f:f(e)>\mathbf1\}$, $\tau(f)=|E_{\mathbf1}(f)|$ and
$\tau_F(f)=|E_{\mathbf1}(f)\cap F|$ for compact $F$.
We set, for $x\ge0$,
\[
 H^\nu(F)=\nu\{f:E_{\mathbf1}(f)\cap F\ne\varnothing\},\qquad
 H_x^\nu(F)=\nu\{f:\tau_F(f)>x\}.
\]
To test whether $E_{\mathbf1}(f)\cap F\ne\varnothing$ it suffices
to use $D_F$ of Section~\ref{s2}, including the right-isolated points
of $F$ for c\`adl\`ag paths. A nonempty $E_y(f)$ is open for continuous
paths and contains some $[t,t+\varepsilon)$, $\varepsilon>0$, for
c\`adl\`ag paths. Thus $|E_y(f)|>0$ in either case, although
$E_y(f)\cap F$ can be nonempty and have measure zero.
Set
\[
 J(x)=J_\nu(x)=\int_A\frac{\1_{\{\tau(f)>x\}}}{\tau(f)}\nu(df),
 \qquad 1/\infty=0.
\]

\begin{theorem}\label{t61}
Let $\TT$ be amenable and unimodular. Suppose $\nu$ is shift-invariant
on $C(\TT,\mathbb R^q)$ or, for $\TT=\mathbb R$, on $D(\mathbb R,\mathbb R^q)$,
and $\nu(A)<\infty$.
For every sequence of compact sets $K_n$ of positive measure
satisfying \eqref{50} we have
\begin{equation}\label{dur}
 \lim_{n\to\infty}\frac{H_x^\nu(K_n)}{|K_n|}=J(x),\qquad x>0 .
\end{equation}
If $H^\nu(K)<\infty$ for every compact $K$,
the limit in \eqref{dur} holds also at $x=0$ and
\begin{equation}\label{64}
 \mathcal H^\nu:=\lim_{n\to\infty}\frac{H^\nu(K_n)}{|K_n|}
 =\inf_{\substack{K\ {\rm compact}\\|K|>0}}\frac{H^\nu(K)}{|K|}
 =J(0)<\infty .
\end{equation}
In particular $\mathcal H^\nu>0$ precisely when
$\nu(A\cap\{\tau<\infty\})>0$.
\end{theorem}

As the proof shows, the conclusion at $x=0$ only requires
$H^\nu(F)<\infty$ for one compact $F$ of positive measure.
The result requires no homogeneity. Integrating $1/\tau_F$ over
$E_{\mathbf1}(f)\cap F$ counts each particle with $\tau_F>0$ once.
A hit of zero duration in $F$ has positive duration in every
neighbourhood of the hit, which allows us to pass to $x=0$.
 
Next, let $Z$ be a nonnegative $\C$-valued field and write $\nu=\nu_Z$.
Substitution of $y_i=1/r_i$ in \eqref{4} yields
$H^\nu(F)=\int_\G\pk*{E_y(Z)\cap F\ne\varnothing}dy$
and $\nu(A)=p$. When $0<p<\infty$, take $\Theta$ and $R$ as in
Section~\ref{tilt}. Given $f\ge0$ and $x\ge0$, write
$\mathcal R_x(f)=\int_\G\1_{\{|E_y(f)|>x\}}dy$.

\begin{corollary}\label{tdur}
Let $Z$ be a nonnegative $\C$-valued field. Suppose $\nu_Z$ is
shift-invariant and $0<p<\infty$.
For every $x\ge0$ we have
\begin{equation}\label{54}
 \frac{J(x)}p=\E*{\frac{\1_{\{\tau(S_R\Theta)>x\}}}{\tau(S_R\Theta)}} .
\end{equation}
If also \eqref{46} holds, then $J(0)>0$ and
\begin{equation}\label{53}
 \frac{J(x)}p
 =\E*{\frac{\mathcal R_x(\Theta)}{\mathcal S_\Pi(\Theta)}}
 =\frac1p\Estar*{\mathcal R_x(Q^{\rm com})}.
\end{equation}
At $x=0$ the expectations may be infinite.
\end{corollary}

When $q=1$, we have $\mathcal R_0(\Theta)=\sup_{t\in\TT}\Theta(t)$
and hence \eqref{53} expresses $J(0)/p$ as the expected ratio of
the supremum to the integral of $\Theta$.
Theorem~5.1 of \cite{Htilt} uses exponential tilting without a Gaussian
assumption to obtain equality for generalised Pickands constants on
$\delta\mathbb Z^d$ with mass $\delta^d$ per point, $\delta>0$, and
a lower bound on $\mathbb R^d$. See \cite{DH20} for the continuous-time
identity on $\mathbb R$ in terms of the spectral tail process.

\subsection{Multivariate Pickands constants}\label{pick}
On $\TT=\mathbb R$ with Lebesgue measure let $0<\kappa\le2$ and
$V\in\mathbb R^{q\times q}$. Set $V_\kappa(t)=|t|^\kappa V$ for $t\ge0$
and $V_\kappa(t)=|t|^\kappa V^\top$ for $t<0$. Suppose
$\Sigma(s,t)=V_\kappa(s)+V_\kappa(-t)-V_\kappa(s-t)$ is a covariance kernel.
The corresponding centred Gaussian process $Y_{\kappa,V}$ has a
continuous version since its coordinate increment variances are
$2V_{ii}|s-t|^\kappa$. Using this version, set
\begin{equation}\label{6}
 X(t)=Y_{\kappa,V}(t)-V_\kappa(t)\mathbf1,\qquad Z(t)=\eu^{X(t)},\qquad
 c=\mathbf1^\top V\mathbf1\ge0 .
\end{equation}
The multivariate Pickands constant in (2.4)--(2.5) of \cite{DHW20} is
\begin{equation}\label{7}
 \mathcal H_{\kappa,V}=\lim_{T\to\infty}\frac1T\int_{\mathbb R^q}
 \eu^{\langle\mathbf1,z\rangle}
 \pk*{X(t)>z\text{ for some }t\in[0,T]}dz .
\end{equation}

By \Cref{gausstilt}, $a(\bar h)=1$, $m^h(h+t)=-V_\kappa(t)\mathbf1$
and $C^h(h+s,h+t)=\Sigma(s,t)$. Thus $\nu_Z$ is shift-invariant
and \eqref{21} yields finite hit intensities on compact sets.
Setting $y_i=\eu^{z_i}$ in \eqref{7} identifies the integral with
$H^{\nu_Z}([0,T])$. Since $Z(0)=\mathbf1$ almost surely,
\Cref{t61} and \eqref{54} yield $\mathcal H_{\kappa,V}=\mathcal H^{\nu_Z}=J(0)$
and, for $x\ge0$,
\begin{equation}\label{55}
 \lim_{T\to\infty}\frac{H_x^{\nu_Z}([0,T])}{T}
 =J(x)=\E*{\frac{\1_{\{\tau(S_RZ)>x\}}}{\tau(S_RZ)}},\qquad
 \tau(S_RZ)=\int_{\mathbb R}\1_{\{X(t)+\log R>\mathbf0\}}dt .
\end{equation}
Here $\log R$ is independent of $Z$ and has independent standard
exponential coordinates. With $k=1$, $w=\mathbf1$ and $V(t)=V_\kappa(t)$,
\eqref{55} identifies the Berman function in (13) of \cite{DHM26}
with the limit in (18) there.

Writing $U(t)=\mathbf1^\top Y_{\kappa,V}(t)$, we have
\[
 \operatorname{Cov}(U(s),U(t))
 =c\bigl(|s|^\kappa+|t|^\kappa-|s-t|^\kappa\bigr),
 \qquad 2c=\operatorname{Var}(U(1))\ge0.
\]
In the time inversion identity
\[
 \left(U(t)/|t|^\kappa\right)_{t\ne0}
 \stackrel d=\left(U(1/t)\right)_{t\ne0}
\]
both centred Gaussian processes have covariance
$\operatorname{Cov}(U(s),U(t))/|st|^\kappa$. Their paths are continuous
away from zero, hence the identity holds on $C(\mathbb R\setminus\{0\})$.
Since $U(0)=0$ and $U$ is continuous at zero, the right-hand side
tends to zero almost surely as $|t|\to\infty$, and hence so does
the left-hand side. Since $\log\mathfrak W_Z(t)=U(t)-c|t|^\kappa$,
\eqref{46} follows for $c>0$.
By \eqref{53}, $J(x)=\E*{\mathcal R_x(Z)/\mathcal S_\Pi(Z)}>0$ since
continuity and strict positivity yield
$\mathcal R_x(Z)\ge\prod_{i=1}^q\min_{0\le t\le x+1}Z_i(t)>0$
almost surely.
See \cite{Sam04d,Sam04c,DiekerYakir2014,hashorva2025cluster,DHM24} for the scalar case.

If $c=0$, then $U\equiv0$ almost surely by continuity. Thus
$\mathfrak W_Z\equiv1$ and
$\mathcal S_\Pi(Z)=\infty$ almost surely.
The sojourn formula \eqref{55} remains valid and the maximal index
can still be positive.

\begin{example}\label{t62}
Let $c=0$ and $\kappa=2$. The coordinate covariances and continuity
yield $Y_{2,V}(t)=tN$ almost surely, where $N=Y_{2,V}(1)$.
Since $\operatorname{Cov}(N)=-\Sigma(1,-1)=2V$, we have $V=V^\top$.
As $c=0$, we obtain $\mathbf1^\top N=0$ almost surely,
$V\mathbf1=\mathbf0$ and $X(t)=tN$. Set
\[
 b=\sum_{i=1}^q(N_i)_+=\sum_{i=1}^q(-N_i)_+=\tfrac12\|N\|_1 .
\]
If $b=0$, then $\tau(S_RZ)=\infty$. If $b>0$, the excursion in
\eqref{55} is
\[
 \left(-\min_{i:N_i>0}\frac{\log R_i}{N_i},\
         \min_{i:N_i<0}\frac{\log R_i}{-N_i}\right).
\]
Given $N$, the two minima are independent exponentials of rate $b$
since they involve disjoint sets of indices. Their sum $\tau(S_RZ)$
thus has the conditional gamma law with shape $2$ and rate $b$.
Integrating its density $b^2t\eu^{-bt}$ against $1/t$ over $(x,\infty)$
in \eqref{55} yields
\[
 J(x)=\E*{b\eu^{-bx}},\quad x\ge0,\qquad
 \mathcal H_{2,V}=\tfrac12\E*{\|N\|_1}=\sum_{i=1}^q\sqrt{V_{ii}/\pi}.
\]
Suppose now that $V\ne0$. Then $N\ne\mathbf0$ and hence $b>0$ almost surely.
Given $N$, the intensity $\nu^{(N)}$ generated by $t\mapsto\eu^{tN}$
is shift-invariant since $\mathbf1^\top N=0$ and satisfies $\nu^{(N)}(A)=1$.
The preceding calculation yields $J_{\nu^{(N)}}(x)=b\eu^{-bx}$.
Thus, for $x>0$, \Cref{t61} implies
\[
 \mathcal R_x(Z)\ge H_x^{\nu^{(N)}}([0,T])
 \sim Tb\eu^{-bx}\to\infty,\qquad T\to\infty .
\]
By monotonicity, $\mathcal R_0(Z)=\infty$ as well and thus both quantities
in the ratio in \eqref{53} are infinite, while \eqref{55} yields
$0<J(x)<\infty$ for every $x\ge0$.
\end{example}

\section{Proofs}\label{s7}

\begin{proof}[Proof of \Cref{t21}]
Take a countable cover by measurable sets $A_n$ of finite mass.
Each depends on countably many evaluations, since the class of such
sets is a $\sigma$-field containing all cylinders. Let $D$ collect these
times. Fix $i$ and take $r_i=2$, $r_j=1$ for $j\ne i$. On
$N_i=\{f:f_i|_D=0\}$ the maps $S_r$ and $S_{1/r}$ leave all these
evaluations unchanged. Thus $S_r(A_n\cap N_i)=A_n\cap N_i$ and
\eqref{2} forces its finite mass to vanish. Taking the union over
$n,i$ and applying \eqref{11} proves the assertions about $V_D$.

We construct a representer. On $V_D$ take the
first tuple $\boldsymbol h$ in an enumeration of $D^q$ for which
$\tau_i(f)=|f_i(h_i)|>0$ for all $i$. Set $b(f)=\prod_{i=1}^q\1_{[1,\eu)}(\tau_i(f))$
on $V_D$ and zero elsewhere. Since the choice of tuple is unchanged
by scaling, we have
\[
 \int_\G b(S_rf)\chi(r)\vartheta(dr)=1,\qquad f\in V_D .
\]
For $F_A(f)=\int_\G\1_A(S_rf)\vartheta(dr)$, Tonelli's theorem,
\eqref{2} and invariance of $\chi(r)\vartheta(dr)$ under inversion yield
\[
 \int_E b(f)F_A(f)\nu(df)
 =\int_A\int_\G b(S_{1/r}f)\chi(r)\vartheta(dr)\nu(df)=\nu(A).
\]
Choose a positive finite density $c$ with respect to $b\nu$ such
that $\int_E cb d\nu=1$, possible since $b\nu$ is nonzero and
$\sigma$-finite. We take $Y$ with $\pk*{Y\in df}=c(f)b(f)\nu(df)$. Then
$Z=c(Y)^{-1/q}Y$ represents $\nu$, since $F_A(S_rf)=\chi(r)F_A(f)$.
Finally, for any representer $W$ of $\nu$ and $F\in\mathfrak H(E)$,
substitution in \eqref{4} yields
$\int_E b(f)F(f)\nu(df)=\E*{F(W)}$.
\end{proof}

\begin{proof}[Proof of \Cref{finitecyl}]
Fix $a\in\TT$ and set $\mathcal N'=(B^{a^{-1}})_\#\mathcal N$.
Since $\pi_{\boldsymbol u}B^{a^{-1}}=\pi_{a\boldsymbol u}$,
{\rm(i)} implies {\rm(ii)}, which implies {\rm(iii)}.
Conversely, under {\rm(ii)} the two counting measures have the same
joint distributions of counts on cylinders, since we can combine
finitely many tuples into one. Almost surely both measures are concentrated on
$E_a=\bigcup_{j\ge1}(C_j\cup B^{a^{-1}}C_j)$. By equality of the
count laws both have finite counts almost surely on each $C_j$ and
$B^{a^{-1}}C_j$. Exercise~2.2 of \cite{LastPenrose2018} applied to
the trace cylinders on $E_a$ yields $\mathcal N'\stackrel d=\mathcal N$.

Suppose {\rm(iii)} holds. If $\mathcal N$ is Poisson, the void
probabilities determine the intensity of each projection, including
infinite values, and hence {\rm(ii)} holds. If
$\mathcal N_{\boldsymbol v}$ is simple, set
$\boldsymbol w=(\boldsymbol v,a^{-1}\boldsymbol v,\boldsymbol u)$.
Since both $\boldsymbol w$ and $a\boldsymbol w$ contain $\boldsymbol v$,
$\mathcal N_{\boldsymbol w}$ and $\mathcal N_{a\boldsymbol w}$
are simple. By {\rm(iii)} their void probabilities agree on all Borel
sets. Theorem~6.11 of \cite{LastPenrose2018} yields equality in law.
Projection onto the last $n$ observations proves {\rm(ii)}.
\end{proof}

\begin{proof}[Proof of \Cref{norm}]
On $\{\mathfrak W_Z(e)>0\}$ the substitution $s=r\od|Z(e)|$
in \eqref{4} yields $\vartheta(dr)=\mathfrak W_Z(e)\vartheta(ds)$,
proving \eqref{pareto}. The restriction to $U_{\bar e}$ has mass $p$.
After division by $p$ its image under $f\mapsto f/|f(e)|$ is $\Law(\Theta)$.

Under \eqref{27}, the first claim in \eqref{pareto} holds without restriction and the
cylinders $\{f:|f(e)|>\mathbf1/m\}$, $m\ge1$, of mass $m^qp$
cover $\nu_Z$-almost every path. Thus $\nu_Z$ is $\sigma$-finite.
To prove \eqref{29} we apply \eqref{25} for $\Theta$ with
$F(f)=\mathfrak W_f(e)H(f/|f(e)|)$, extended by zero.
Conversely, taking $H(f)=\1_{\{\mathfrak W_f(h)=0\}}$ in \eqref{29}
yields $\mathfrak W_\Theta(h)>0$ almost surely for each fixed $h$,
since $\mathfrak W_\Theta(e)=1$. Applying this at $h^{-1}$ and
taking $H\in\mathfrak H(E)$ in \eqref{29} yields \eqref{25} for
$\Theta$ and hence shift invariance of $\nu_Z$ by \eqref{5}.
\end{proof}

\begin{proof}[Proof of \Cref{t37}]
We take a jointly measurable representer $Z$ and, independently of it,
a vector $V$ with strictly positive density on $\G$. By \eqref{4},
the law of $Y=S_VZ$ and $\nu$ have the same null sets, and by shift
invariance this holds also for the law of $B^uY$ for each $u\in\TT$.

Let $t_n\to t$, $h_n=t_nt^{-1}$ and let $K$ be a compact
neighbourhood of $e$. We set
$L(u,\omega)=\1_K(u)\arctan F(B^uY(\omega))$.
Since $(B^uY)(v)=V\od Z(u^{-1}v)$ for each $v\in\TT$, cylindrical
measurability of $F$ implies joint measurability of $L$.
We use only fixed shifts on $\X$. Continuity of left translations in
$L^1(\lambda)$ and dominated convergence yield
\[
 \lim_{n\to\infty}\|L(h_n\cdot,\cdot)-L\|_{L^1(\lambda\otimes\Pp)}=0.
\]
Passing to a subsequence and applying Fubini's theorem, we find
$u\in K^\circ$ such that $F(B^{h_{n_k}}B^uY)$ converges to $F(B^uY)$
almost surely. Thus $F(B^{h_{n_k}}f)$ converges to $F(f)$ for
$\nu$-almost every $f$. Replacing $f$ by $B^tf$ yields
\begin{equation}\label{asF}
 \lim_{k\to\infty} F(B^{t_{n_k}}f)=F(B^tf)
 \qquad\text{for $\nu$-almost every }f .
\end{equation}

In (i) the exceptional set in \eqref{asF} is scale-invariant and
hence null under the law of every representer by \eqref{11}.
In (ii) we write $F_k=F\circ B^{t_{n_k}}$ and $F_0=F\circ B^t$.
Since their $L^1(\nu)$ norms agree, applying dominated convergence
in \eqref{asF} to
\[
 0\le |F_k|+|F_0|-|F_k-F_0|\le 2|F_0|
\]
yields $\lim_{k\to\infty}\|F_k-F_0\|_{L^1(\nu)}=0$.
In both cases the argument applies to every subsequence of $(t_n)$.

To prove (iii), take $F(f)=\prod_{i=1}^q f_i(h_i)$ in (i). Then
$Y_{\boldsymbol h}(t)=F(B^{t^{-1}}W)$ is stochastically continuous and
$\E*{|Y_{\boldsymbol h}(t)|}=a(t\boldsymbol h)=a(\boldsymbol h)<\infty$ by shift
invariance. The same subsequence argument and dominated convergence
as in (ii), now under $\Pp$, yield $L^1$-continuity.
\end{proof}

\begin{proof}[Proof of \Cref{t35}]
Since $L^-$ has no fixed jumps, for $u<v\le0$ we have
$X(v)-X(u)=L^-(-u)-L^-(-v)$ almost surely. Under shift invariance
we take $h=1$ and $G(x)=g(-x(-1))$ in \eqref{logtilt}. As $-X(-1)=L^-(1)$ almost surely and
$-(\Delta_1X)(-1)=L^+(1)$, varying the nonnegative Borel function
$g$ yields \eqref{33}.

Conversely, \eqref{33} implies $\E*{\eu^{\langle\mathbf1,L^+(1)\rangle}}=1$.
The Esscher transform of $L^+$ has the same law at time one as
$L^-$. Since this law determines a L\'evy process, \eqref{33} holds
with $1$ replaced by any $t\ge0$.

It suffices to consider $s>0$, since invariance under a shift implies
invariance under its inverse. For observations of $\Delta_sX$ at $t_i$,
adjoin $0,s$ to the times $s+t_i$.
The density $\eu^{\langle\mathbf1,L^+(s)\rangle}$ of $\Pp_s$ factorises
over the successive increments in $[0,s]$. By \eqref{33} these acquire
the increment laws of $L^-$, while all other increments retain their
laws and independence is preserved. Thus $\Delta_sX$ under $\Pp_s$
has the law of $X$ under $\Pp$, and \eqref{logtilt} follows.
\end{proof}

\begin{proof}[Proof of \Cref{gausstilt}]
Tilting a Gaussian vector by the normalised exponential of
$\langle\mathbf1,X(u)\rangle$ adds its covariance with this variable
to the mean and leaves the covariance unchanged. Applying this to
finite vectors of increments yields both formulas. By \eqref{pareto} with $e$ replaced by $u$,
$\nu_Z$ determines $a(\bar u)$ and the law of $\eu^{X^u}$ under
$\Pp_u$, and these determine $\nu_Z$. Apply this equivalence
to $Z$ and $B^hZ$ and use \eqref{5}.
\end{proof}

\begin{proof}[Proof of \Cref{t46}]
We first recover the marginal variances from two-point maxima.
Given $1\le i\le q$ and $u,t\in\TT$, set
\[
 r=\frac{a(\bar u_i(t))}{a(\bar u)}=\mathbb E_u\{\eu^{X_i^u(t)}\},\qquad
 \sigma^2=C^u_{ii}(t,t).
\]
Under $\Pp_u$, $\eu^{X_i^u(t)}$ has the law of
$Y_\sigma=r\eu^{\sigma G-\sigma^2/2}$ with $G$ standard normal.
If $\sigma'>\sigma\ge0$, $Y_{\sigma'}\stackrel d=Y_\sigma D$ with
$D$ an independent nondegenerate lognormal variable of mean one.
Since $zD$ takes values on both sides of one for every $z>0$,
$\E*{\max(1,zD)}>\max(1,z)$. Conditioning on $Y_\sigma$ shows that
$L_i^u(t)/a(\bar u)=\E*{\max(1,Y_\sigma)}$ increases strictly with
$\sigma$ for fixed $r$. Thus we recover $\sigma^2$ and
$m_i^u(t)=\log r-\sigma^2/2$.

Since $\Gamma(u,t)=C^u(t,t)$, polarisation yields
\[
 2C^u_{ii}(s,t)=\Gamma_{ii}(u,s)+\Gamma_{ii}(u,t)-\Gamma_{ii}(s,t),
 \qquad 1\le i\le q .
\]
With $u$ fixed, \eqref{66} determines both entries of every retained
pair since $C^u_{ji}(s,t)=C^u_{ij}(t,s)$. If $i$ is a leaf of the
forest with neighbour $j$, only $C^u_{ij}(s,t)$ is missing in row $i$.
Subtract the known off-diagonal entries in \eqref{rows} and
interchange $s,t$ to recover the reverse entry.
Deleting this edge and iterating recovers $C^u$. By \Cref{gausstilt}
one such $u$ suffices for identification. Comparing $Z$ and $B^hZ$,
translating also $u$, proves the stationarity criterion.

Conversely, orient a cycle of omitted pairs. In \Cref{tskew} take
$J_{ij}=-J_{ji}=\varepsilon$ along its directed edges and all other
entries zero. Then $J\mathbf1=0$ and $\|J\|_{\rm op}<1$ for small
$\varepsilon>0$. The systems for $(0,0)$ and $(0,1)$ still agree at
every pair of times. For each retained pair $J_{ij}=0$
implies $C^u_{ij}(s,t)=0$ and hence \eqref{66} yields $a(\bar u_{ij}(s,t))=1$
in both systems. On a directed edge $i\to j$ with $i<j$, the calculation
in \Cref{tskew} for $(0,1)$ yields $\log a(\bar u_{ij}(s,t))=\pi\varepsilon$
at $(s,t,u)=(\pi/2,\pi,0)$ and $-\pi\varepsilon$ after translation
by $\pi$. Thus only the first system is stationary.
\end{proof}

\begin{proof}[Proof of \Cref{overlap}]
The diagonal of $K_\nu$ is $a$ and
$L_i^u(t)=a(\bar u)+a(\bar u_i(t))-K_\nu(\bar u,\bar u_i(t))$.
Thus \Cref{t46} yields (i), the converse of (24) in
\cite{Hashorva2026Multihomogeneous}. A forest has at most $q-1$
edges. Retaining all $i<j<q$ attains the bound in (ii), and $u=e$
suffices by \Cref{gausstilt} and the proof of \Cref{t46}.
This gives (iii) when $q\le2$. The two-time laws determine $\Gamma$
and hence the symmetric part of $C^u(s,t)$ by polarisation.
By \eqref{rows} they also fix the off-diagonal row sums, proving (iv).
\end{proof}

\begin{proof}[Proof of \Cref{t41}]
In view of \eqref{5} and \eqref{34}, stationarity of the mixture is equivalent to
\begin{equation}\label{63}
 \sum_{k=1}^n(B^h)_\#\mu_k=\sum_{k=1}^n\mu_k,\qquad h\in\TT .
\end{equation}
In particular, componentwise stationarity suffices.

\emph{(i)} Distinct log-Gaussian laws are linearly independent, even
with singular covariances. See \cite{Teicher1963,YakowitzSpragins1968}
for finite normal mixtures. Indeed, finitely many evaluations of the
logarithm distinguish any finite family of distinct laws. Project the
resulting normal vectors onto a line with distinct mean--variance
pairs $(m_j,v_j)$, $1\le j\le l$. Such a direction exists since, for
each pair of laws, the differences of the projected means and variances
are linear and quadratic forms in the direction, at least one nonzero.
A linear relation would imply $\sum_{j=1}^l d_j\eu^{rm_j+r^2v_j/2}=0$
for every real $r$. Divide by the exponential with largest variance
and, in case of a tie, largest mean. Letting $r\to\infty$ and repeating
proves that all coefficients vanish.

Restrict $(B^h)_\#\mu_k$ to $\{f:f(e)>\mathbf1\}$ and denote its
image under $f\mapsto f/f(e)$ by $T_{k,h}$. By \eqref{pareto},
for bounded measurable $F$ we have
\[
 T_{k,h}(F)=w_k\E*{\mathfrak W_{Z_k}(h^{-1})
 F\left(\frac{B^hZ_k}{Z_k(h^{-1})}\right)} .
\]
This measure has mass $w_kp_{Z_k}(h^{-1})\in(0,\infty)$ and determines
$(B^h)_\#\mu_k$ by the first claim in \eqref{pareto}. Dividing by its mass yields a
log-Gaussian law by \Cref{gausstilt}. Since $T_{k,e}=w_kP_k$,
\eqref{63} implies
$\sum_{k=1}^n T_{k,h}=\sum_{k=1}^n w_kP_k$.
By linear independence each of the $n$ distinct laws on the right
must occur on the left. Thus $T_{k,h}=w_{\varpi_h(k)}P_{\varpi_h(k)}$
for a unique permutation $\varpi_h$, proving \eqref{36}.
Conversely, summing \eqref{36} yields \eqref{63}.
Uniqueness and $B^hB^g=B^{hg}$ imply
$\varpi_{hg}=\varpi_h\circ\varpi_g$.

Let $F$ be a bounded continuous cylinder function. The map
$h\mapsto T_{k,h}(F)$ is continuous by path continuity and dominated
convergence. When $h^{-1}$ lies in a compact set $K$, the integrand is
bounded in absolute value by
$\|F\|_\infty\prod_{i=1}^q\rho_{K,i}(Z_k)$, integrable by \eqref{21}.
Such functions separate the finitely many measures $w_jP_j$ and 
hence $\varpi$ is continuous. On a connected group
$\varpi_h=\varpi_e$ for every $h$.

\emph{(ii)} Let $\Theta_k$ have the law in \eqref{28} for $Z_k$.
Then $\Theta_k$ is log-Gaussian and \eqref{pareto} yields
$\nu_{Z_k}=\gamma_k\nu_{\Theta_k}$. Consequently
\[
 \nu_Z=\left(\sum_{j=1}^n w_j\gamma_j\right)
        \sum_{k=1}^n\widetilde w_k\nu_{\Theta_k}.
\]
Apply {\rm(i)} after merging equal laws of the normalised marks.
On a connected group this proves \eqref{35} for the original components since
proportional intensities are shift-invariant simultaneously.
Condition \eqref{19} follows from \eqref{34} and \eqref{21}.

\emph{(iii)} Continuity is measurable on the c\`adl\`ag space
as it is equivalent to uniform continuity on the rationals of each
$[-m,m]$, $m\ge1$. It is preserved by shifts and scalings. A
log-L\'evy component with zero L\'evy measures on both half-lines is
log-Gaussian. Otherwise jumps of the logarithm larger in norm than
some $\varepsilon>0$ occur at a positive Poisson rate on at least
one half-line. Such paths are discontinuous almost surely.
Restricting the stationary intensity to continuous paths therefore
isolates the log-Gaussian mixture, up to a constant, and {\rm(ii)}
applies whenever this restriction is nonzero.

Merge equal remaining laws, writing $\mu_k$ for the sum of the
corresponding weighted intensities. The measures
$M_k=\Law(L_k^+(1),L_k^-(1))$ are distinct since the time-one laws
determine the two independent L\'evy processes. Choose a finite
family $\mathcal A$ of Borel subsets of $\mathbb R^{2q}$ separating
the $M_k$, one set for each pair of distinct laws.

For $j\ge0$ put
$I_j(f)=((\Delta_j\log f)(1),(\Delta_{-j-1}\log f)(1))$,
taking $I_j(f)=0$ if any of the four endpoint values lies outside
$\G$. Let $E_k$ consist of the discontinuous paths satisfying
\[
 \lim_{N\to\infty}\frac1N\sum_{j=0}^{N-1}
 \1_{\{I_j(f)\in A\}}=M_k(A),\qquad A\in\mathcal A .
\]
These sets are measurable, disjoint and scale-invariant. For fixed
$h\in\mathbb R$ there are almost surely no jumps at any of the
countably many endpoints below. Hence \eqref{32} yields, for every
integer $j>|h|$,
\[
 I_j(B^hZ_k)=
 \begin{pmatrix}
 L_k^+(j+1-h)-L_k^+(j-h)\\
 L_k^-(j+1+h)-L_k^-(j+h)
 \end{pmatrix}.
\]
These pairs are independent with common law $M_k$. Thus
$B^hZ_k\in E_k$ almost surely by the strong law. Both $\mu_k$
and $(B^h)_\#\mu_k$ are therefore concentrated on $E_k$.
Restricting \eqref{63} to $E_k$ proves shift invariance of $\mu_k$
and hence of each proportional term merged into it.
\end{proof}

\begin{proof}[Proof of \Cref{t52}]
Fix $a\in\TT$. The map $(v,r,f)\mapsto(av,r,f)$ preserves
$\lambda\otimes\vartheta\otimes\Law(Q)$ by left invariance of $\lambda$.
It therefore preserves the law of the underlying Poisson random measure.
Since $B^aS_rB^vf=S_rB^{av}f$, this proves stationarity of \eqref{43}.
Taking mean counts yields \eqref{42}, and radial integration yields
\eqref{44}.

By \eqref{44}, conditions \eqref{41} and \eqref{19} are equivalent.
Moreover, \eqref{17} holds for $Q$ precisely when it holds for
$Z^{Q,N}$ in \eqref{45}, since shifts and positive scaling preserve
identically zero coordinates. The assertion now follows from
Section~\ref{cylinders}.
\end{proof}

\begin{proof}[Proof of \Cref{t54}]
Write $\nu=\nu_Z$. By shift invariance,
$\E*{\mathfrak W_Z(t)}=p$ for every $t\in\TT$. Independently of
$Z$ take independent times $T_j$, $j\ge1$, with common probability
law $\eta$ equivalent to $\lambda$. By joint evaluation and
\eqref{46}, $\eta\{t:\mathfrak W_Z(t)=0\}<1$ almost surely. Hence
\[
 \pk*{\mathfrak W_Z(T_j)=0\text{ for all }j\ge1\mid Z}
 =\lim_{n\to\infty}\eta\{t:\mathfrak W_Z(t)=0\}^n=0
 \quad\text{almost surely}.
\]
By Fubini's theorem we may fix a sequence $(t_j)_{j\ge1}$ with
$\pk*{\mathfrak W_Z(t_j)>0\text{ for some }j\ge1}=1$.
This implies $p>0$. By \eqref{11}, the cylinders
$\{f:|f(t_j)|>\mathbf1/m\}$ and $\{g:g(t_j)>1/m\}$, $j,m\ge1$,
cover almost every path for $\nu$ and $\nu_{\mathfrak W_Z}$,
respectively. Their masses $m^qp$ and $mp$ prove $\sigma$-finiteness.
For every nonnegative measurable scalar functional $F$ homogeneous
of degree one, $f\mapsto F(\mathfrak W_f)$ belongs to $\mathfrak H(\C)$.
Since $\mathfrak W_{B^af}=B^a\mathfrak W_f$, \eqref{25} yields
stationarity of the scalar system.

Take $Q=Q^{\rm com}$ under $\Pp^*$. Then $\mathcal S_\Pi(Q)=p$
almost surely by \eqref{47}. By \eqref{11} and \eqref{46} we have
$0<\mathcal S_\Pi(f)<\infty$ for $\nu$-almost every $f$.
We claim that for every $v\in\TT$
\[
 \nu_Q(df)=\frac{\mathfrak W_f(e)}{\mathcal S_\Pi(f)}\nu(df),
 \qquad
 (B^v)_\#\nu_Q(df)=\frac{\mathfrak W_f(v)}{\mathcal S_\Pi(f)}\nu(df).
\]
In \eqref{4} the tilt \eqref{28} and scaling \eqref{47} contribute
the factor $(\mathfrak W_Z(e)/p)(p/\mathcal S_\Pi(Z))$.
With $f=S_rZ$ this equals $\mathfrak W_f(e)/\mathcal S_\Pi(f)$
for every $r\in\G$, proving the first identity.
The second follows by shift invariance of $\nu$ and $\mathcal S_\Pi$
since $\mathfrak W_{B^{v^{-1}}f}(e)=\mathfrak W_f(v)$.
The second density integrates to one in $v$ for $\nu$-almost every
$f$. Hence \eqref{42} yields $\nu_Q^{\rm cl}=\nu$ by Tonelli's theorem,
as in the averaging identity preceding Lemma~6.1 of
\cite{Hashorva2026Multihomogeneous}.
The final assertion follows from \Cref{t52}.
\end{proof}

\begin{proof}[Proof of \Cref{indep}]
Necessity follows by taking mean counts and evaluating at $t$.
Conversely, suppose $\nu_Z$ is shift-invariant and fix $h\in\TT$
with $\Xi_h\stackrel d=\Xi$. We prove invariance under $B^{h^{-1}}$.
We identify each positive path $f$ with $(f(e),f/f(e))$ by a
bimeasurable map onto the space of such pairs.
Under this shift $(r,Z)$ becomes $(r\od D,W)$, where
$D=Z(h)$ and $W(t)=Z(ht)/D$. Since $Z(e)=\mathbf1$, \Cref{norm}
with $h^{-1}$ in \eqref{29} yields
\begin{equation}\label{marktilt}
 \E*{\chi(D)H(W)}=\E*{H(Z)}
\end{equation}
for every bounded measurable $H$.

Moving each point $r$ independently to $r\od D$ preserves the law
of $\Xi$. At each point we take $n$ independent copies $(D_k,W_k)$
of $(D,W)$ and a further independent copy $Z_0$ of $Z$. We denote
by $A_n$ the coordinatewise product of $D_1,\ldots,D_n$.
After $n-1$ moves followed by the shifted marking we obtain the pair
$(r\od A_n,W_n)$, whereas $n$ moves followed by the original marking
yield $(r\od A_n,Z_0)$. For every $n$ the two resulting systems
therefore have laws $\Law((B^{h^{-1}})_\#\mathcal N)$ and
$\Law(\mathcal N)$, respectively.

We compare their Laplace functionals at a nonnegative measurable
function $F(r,z)$ vanishing for $r\notin U$, where
$\vartheta(U)<\infty$. We set $g=1-\eu^{-F}$ and
$\bar g(r)=\E*{g(r,Z)}$. Conditionally on $\Xi$ the Laplace functionals
are products of factors in $[0,1]$. We bound the absolute difference
by the sum of the absolute differences of the factors, first over
finitely many points and then by exhaustion. Since $A_n$ is symmetric in the independent copies, we may replace $g(r\od A_n,W_n)$ inside the expectation by its average
over $W_1,\ldots,W_n$. Taking mean counts and substituting
$x=r\od A_n$, we bound the absolute difference of the two
Laplace functionals by
\begin{align*}
 &\int_\G\left|\E*{\frac1n\sum_{k=1}^n g(r\od A_n,W_k)
                        -\bar g(r\od A_n)}\right|\vartheta(dr)\\
 &\qquad\le \int_U\E*{\chi(A_n)
       \left|\frac1n\sum_{k=1}^n g(x,W_k)-\bar g(x)\right|}
       \vartheta(dx)
 \le \frac{\vartheta(U)}{2\sqrt n}.
\end{align*}
Indeed, under the probability measure with density
$\chi(A_n)=\prod_{k=1}^n\chi(D_k)$, \eqref{marktilt} implies that
$W_1,\ldots,W_n$ are independent with law $\Law(Z)$. The last
inequality follows by bounding the variance of each $g(x,W_k)$ by $1/4$. Letting $n\to\infty$ and
then taking $U=(1/m,\infty)^q$, $m\to\infty$, proves invariance
under $B^{h^{-1}}$.

The shifts preserving the law of $\mathcal N$ form a subgroup.
Applying \eqref{shiftL} to indicators, we obtain $L^1$-continuity
of every finite vector of shifted counts on sets of finite $\nu_Z$-mass.
Thus the joint laws of these counts are invariant under the closure
of the subgroup. Since $\{f:f(e)>\mathbf1/m\}$ has mass $m^q$ and
these sets increase to a set of full $\nu_Z$-measure, restriction to
them and passage to the limit yield the same invariance for arbitrary
counts. This proves the last assertion.
\end{proof}

\begin{proof}[Proof of \Cref{gcluster}]
If \eqref{clind} holds, then $\nu_Q^{\rm cl}=\nu_Z$.
Evaluating both measures on $\{f:f(0)>\mathbf1\}$ gives
$\E*{\mathcal S_\Pi(Q)}=1$ by \eqref{42}. Since $Q$ is positive and
continuous, \eqref{46} follows from \eqref{42} and \eqref{4} by
invariance of $\{f:0<\mathcal S_\Pi(f)<\infty\}$ under shifts and scalings.

Assume \eqref{46}. By \Cref{indep}, $\nu_Z$ is shift-invariant.
Thus $\E*{\eu^{L(s)}}=1$ and, by \eqref{37},
$\Gamma(s,s+h)=\Gamma(0,h)$ for every $s$. If $\operatorname{Var}(L(h))=0$
for some $h\ne0$, then $L(s+h)-L(s)$ is deterministic and hence zero.
By continuity $\eu^L$ is almost surely periodic, contradicting
\eqref{46}. Thus \eqref{regpower} is well defined and summing the
covariances gives $\mathbf1^\top\alpha=1$.

Independently for each particle $f$ choose $v$ with conditional density
$\mathfrak W_f(v)/\mathcal S_\Pi(f)$ and put
\[
 W(t)=\frac{f(v+t)}{f(v)},\qquad
 y=\log f(v)+\alpha\log\mathcal S_\Pi(W),\qquad
 g_i(t)=W_i(t)\mathcal S_\Pi(W)^{-\alpha_i}.
\]
Then $f=S_{\eu^y}B^vg$. Under a shift of $f$ the conditional law of $v$
is translated by the same amount, with $y,g$ unchanged. Hence the process $\mathcal M$
of $(v,\eu^y)$ is stationary in $v$. The triples $(v,y,g)$ have intensity
\[
 \Lambda(dv,dy,dg)=dv\,\vartheta_{\log}(dy)\,\mu(dg),\qquad
 \vartheta_{\log}(dy)=\eu^{-\mathbf1^\top y}dy,\qquad \mu=\Law(Q^{(\alpha)}).
\]
Indeed, at fixed $v$, shift invariance allows us to write
$f(v+\cdot)=S_{\eu^z}Z$ in \eqref{4}. Then $W=Z$ and
$\vartheta_{\log}(dz)=\mathcal S_\Pi(Z)\vartheta_{\log}(dy)$,
cancelling the density $1/\mathcal S_\Pi(Z)$ of the centre.

We show that independently marking $\mathcal M$ with law $\mu$ gives
the same law of the triples. Put $k=\sqrt2\,h$,
$C=\Gamma(0,h)+\Gamma(0,k)$ and $\mathsf H=(\ker C)^\perp$.
For $u\in\ker C$ both increment variances vanish, so by \eqref{37}
and continuity $u^\top(X-m)$ almost surely has periods $h$ and $k$.
Since $k/h$ is irrational and $X(0)=0$, this process vanishes identically.
Also $u^\top\alpha=0$ by \eqref{regpower}. Thus $\mu$-almost surely
$\log g(t)-m(t)\in\mathsf H$ for every $t$.

Before marking, displace each initial log point $x$ independently by
a sum $A_n$ of $n$ independent copies of $X(h)+X'(k)$, where $X'$
is an independent copy of $X$. Each of the two successive displacements
preserves the initial law by \Cref{indep}. Write $K_n(x,\cdot)$ for
the law of the triple obtained from $f=S_{\eu^{x+A_n}}Z$ with $Z$
independent of $A_n$. Since $x+A_n=y+\log g(-v)$, substituting
$z=x+a$ in $\vartheta_{\log}(dx)$ gives
\[
 \vartheta_{\log}(dx)K_n(x,dv,dy,dg)
 =\Lambda(dv,dy,dg)\pk*{y+\log g(-v)-A_n^*\in dx},
\]
where $\pk*{A_n^*\in da}=\eu^{\mathbf1^\top a}\pk*{A_n\in da}$.
The tilt leaves the Gaussian covariance $nC$ unchanged.

Given a measurable $F\ge0$ vanishing outside a set of finite $\Lambda$-measure, put
\[
 G(v,y,g)=\eu^{-F(v,y,g)}-\int\eu^{-F(v,y,g')}\mu(dg').
\]
Then $G\in L^1(\Lambda)$ and $\int G(v,y,g)\mu(dg)=0$. Conditionally on
the initial points the Laplace functionals are products with factors
differing by $K_nG(x)$. As in the proof of \Cref{indep}, Campbell's
formula bounds the absolute difference of the Laplace functionals by
\begin{align*}
 \int |K_nG(x)|\,\vartheta_{\log}(dx)
 &=\sup_{|\psi|\le1}\left|\int G(v,y,g)
 \E*{\psi(y+\log g(-v)-A_n^*)}\,d\Lambda\right|\\
 &\le\int |G(v,y,g)|\,\|\varphi(\cdot-w/\sqrt n)-\varphi\|_{L^1(\mathsf H)}
 \,d\Lambda ,
\end{align*}
where $w=\log g(-v)-m(-v)$ and $\varphi$ is the centred Gaussian
density on $\mathsf H$ with covariance $C|_{\mathsf H}$. Indeed, by
centring we may subtract $\E*{\psi(y+m(-v)-A_n^*)}$ inside the first
integral on the right. The two Gaussian laws differ by a translation
by $w\in\mathsf H$. The norm is bounded by two and tends to zero by
continuity of translations in $L^1(\mathsf H)$. Dominated convergence
and exhaustion by sets of finite $\Lambda$-measure give equality in law
of the triples. Mapping $(v,y,g)$ to $S_{\eu^y}B^vg$ proves \eqref{clind}.
\end{proof}

\begin{proof}[Proof of \Cref{t61}]
Write $E=E_{\mathbf1}(f)$. Every nonempty $E$ meets $D_0$.
Hence the sets $\{f:f(t)>\mathbf1\}$, $t\in D_0$, each of mass
$\nu(A)<\infty$, cover $\{\tau>0\}$. We restrict $\nu$ to this
$\sigma$-finite set.

We first prove \eqref{dur} for $x>0$. Set $g_x(u)=\1_{\{u>x\}}/u$
for $0<u<\infty$ and
$g_x(0)=g_x(\infty)=0$. Let $U_n$ have law
$\lambda(\cdot\cap K_n)/|K_n|$ and set $\tau_n=|E\cap U_n^{-1}K_n|$.
Writing $\1_{\{\tau_{K_n}>x\}}=\tau_{K_n}g_x(\tau_{K_n})$ and
translating each $t\in K_n$ to $e$, we obtain
\[
 \frac{H_x^\nu(K_n)}{|K_n|}
 =\frac1{|K_n|}\int_{K_n}\int_A g_x(|E\cap t^{-1}K_n|)\nu(df)\lambda(dt)
 =\int_A\E*{g_x(\tau_n)}\nu(df).
\]
Fix $f$. For every Borel set $B\subset E$ of finite measure,
right invariance of $\lambda$ yields
\[
 \E*{(|B|-\tau_n)_+}
 \le\E*{|B\setminus U_n^{-1}K_n|}
 =\int_B\frac{|K_ns\setminus K_n|}{|K_n|}\lambda(ds)
 \longrightarrow0 .
\]
The limit follows by \eqref{50} with $C=\{e,s\}$ and dominated
convergence. Since $\tau_n\le\tau$, taking $B=E$ for $\tau<\infty$
and $B=E\cap C_m$ of arbitrarily large measure otherwise yields
$\tau_n\to\tau$ in probability.
When $\tau=x$, the inequality $\tau_n\le x$ implies $g_x(\tau_n)=0$.
Hence $\E*{g_x(\tau_n)}\to g_x(\tau)$ in all cases since
$g_x\le1/x$. Dominated convergence on $A$ proves \eqref{dur}.

We turn to $x=0$. For every compact $F$ of positive measure,
shift invariance yields
\[
 |F|J(0)=\int_{\{\tau>0\}}\frac{\tau_F}{\tau}\nu(df)
 \le H_0^\nu(F)\le H^\nu(F).
\]
In fact, finiteness of $H^\nu(F)$ for one such $F$ suffices.
A hit at $t\in K$ implies a hit in $sF$ for every $s\in tF^{-1}\subset KF^{-1}$.
Integrating over $s$ and using shift invariance yields
$|F|H^\nu(K)\le |KF^{-1}|H^\nu(F)$ for every compact $K$.
Take a compact symmetric neighbourhood $V$ of $e$ and set
$v=|\operatorname{int}V|>0$.
If $t\in E\cap F$ and $\tau_{FV^2}\le x$, then for each
$s\in t\operatorname{int}V$ we have $t\in\operatorname{int}(sV)$
and $sV\subset FV^2$. Continuity or right continuity therefore yields
$0<\tau_{sV}\le x$, hence
\[
 v\1_{\{E\cap F\ne\varnothing,\ \tau_{FV^2}\le x\}}
 \le\int_{FV}\1_{\{0<\tau_{sV}\le x\}}\lambda(ds).
\]
Integrating with respect to $\nu$ and using
$\tau_{sV}(f)=\tau_V(B^{s^{-1}}f)$, we obtain
\[
 H^\nu(F)\le H_x^\nu(FV^2)
       +\frac{|FV|}{v}\nu\{0<\tau_V\le x\}.
\]
By \eqref{50}, $|K_nV|/|K_n|$ and $|K_nV^2|/|K_n|$ tend to one,
and $K_nV^2$ satisfies \eqref{50} by applying it to $V^2C$.
Thus \eqref{dur} yields for $x>0$
\[
 \limsup_{n\to\infty}\frac{H^\nu(K_n)}{|K_n|}
 \le J(x)+\frac1v\nu\{0<\tau_V\le x\}.
\]
As $x\downarrow0$, $J(x)\uparrow J(0)$ and the last term vanishes
since $\nu\{\tau_V>0\}\le H^\nu(V)<\infty$. The lower bound for every
$F$ proves \eqref{64} and \eqref{dur} at zero. The positivity criterion
follows from the definition of $J(0)$.
\end{proof}

\begin{proof}[Proof of \Cref{tdur}]
When $Z$ is nonnegative, \eqref{pareto} reads
$\nu(\cdot\cap A)=p\Law(S_R\Theta)$, which implies \eqref{54}.

Assume \eqref{46} and take $Q=Q^{\rm com}$ under $\Pp^*$. By \eqref{48},
$\nu=\nu_Q^{\rm cl}$ and $\mathcal S_\Pi(Q)=p$ almost surely.
With $y_i=1/r_i$ we have $E_{\mathbf1}(S_rB^vQ)=vE_y(Q)$ and
$|E_y(Q)|\le p/\chi(y)$. The shifts $v$ with $S_rB^vQ\in A$ form
$E_y(Q)^{-1}$, of measure $|E_y(Q)|$ by unimodularity. When $|E_y(Q)|>x$,
this cancels the denominator in $J(x)$ and hence \eqref{42} yields
$J(x)=\Estar*{\mathcal R_x(Q)}$. As
$E_y(S_rf)=E_{y/r}(f)$, both $\mathcal R_x$ and $\mathcal S_\Pi$
scale by $\chi(r)$. Since $Z(e)>\mathbf0$ almost surely under $\Pp^*$,
\eqref{47} and \eqref{28} yield
\[
 \frac{J(x)}p
 =\Estar*{\frac{\mathcal R_x(Z)}{\mathcal S_\Pi(Z)}}
 =\E*{\frac{\mathcal R_x(\Theta)}{\mathcal S_\Pi(\Theta)}} .
\]
Finally $\Theta(e)=\mathbf1$ implies $\mathcal R_0(\Theta)\ge1$
almost surely, proving $J(0)>0$.
\end{proof}

\section*{Declaration of generative AI use}
The author used ChatGPT (OpenAI, GPT-6.3) in the mathematical development
and revision of this paper. In particular, ChatGPT helped formulate the
stationarity criterion and derive the independent cluster representation
in Section~\ref{ind}. It also assisted in deriving and checking proofs,
constructing and analysing examples, searching the literature and
revising the text.
The author used Fable~5.2 (Anthropic) to review the proofs and suggest
simplifications. The author reviewed and edited the resulting material
and takes full responsibility for the content of this paper.


\end{document}